\documentclass[11pt,a4paper]{amsart}
\usepackage[T1]{fontenc}
\usepackage{lmodern}
\usepackage[utf8]{inputenc}
\usepackage[hmargin=1in,vmargin=0.92in]{geometry}
\usepackage{amsmath,amssymb,amsthm,mathtools}
\usepackage[expansion=false]{microtype}
\usepackage{needspace}
\usepackage{xcolor}
\usepackage{cite}
\usepackage[hidelinks]{hyperref}
\usepackage{bookmark}
\allowdisplaybreaks[2]
\numberwithin{equation}{section}
\newtheorem{theorem}{Theorem}[section]
\newtheorem{proposition}[theorem]{Proposition}
\newtheorem{lemma}[theorem]{Lemma}
\newcommand{\R}{\mathbb R}
\newcommand{\Z}{\mathbb Z}
\newcommand{\ii}{\mathrm i}
\newcommand{\dd}{\,\mathrm d}
\newcommand{\supp}{\operatorname{supp}}
\newcommand{\Ren}{\operatorname{Re}}
\newcommand{\eps}{\varepsilon}
\newcommand{\wh}{\widehat}
\newcommand{\one}{\mathbf 1}
\newcommand{\pn}[1]{\par\Needspace{3\baselineskip}\smallskip\noindent\textit{#1.}\enspace}
\newcommand{\Sch}{\ii\partial_t+\Delta}
\newcommand{\av}[1]{\langle #1\rangle}
\newcommand{\Ltwo}{L^2_{t,x}}
\title[Scattering for the 3D cubic NLS]{Scattering for the radial defocusing cubic Schr\"odinger equation in $\dot H^{\frac{1}{2}}(\mathbb{R}^3)$}

\author[M. Chen]{Meng Chen}
\address[Meng Chen]{School of Mathematics and Statistics, Beijing Institute of
Technology, Key Laboratory of Algebraic Lie Theory and Analysis, Ministry of
Education, Beijing 100081, China}
\email{mchen@bit.edu.cn}

\author[J. Shen]{Jia Shen}
\address[Jia Shen]{School of Mathematical Sciences and LPMC, Nankai University,
Tianjin 300071, China}
\email{shenjia@nankai.edu.cn}

\author[Q. Su]{Qingtang Su}
\address[Qingtang Su]{Academy of Mathematics and Systems Science, Chinese
Academy of Sciences, Beijing, China, and Morningside Center of Mathematics,
Beijing, China}
\email{suqingtang@amss.ac.cn}

\author[Y. Wu]{Yifei Wu}
\address[Yifei Wu]{School of Mathematical Sciences, Nanjing Normal University,
Nanjing 210046, China}
\email{yerfmath@gmail.com}

\author[Z. Zhao]{Zehua Zhao}
\address[Zehua Zhao]{School of Mathematics and Statistics, Beijing Institute of
Technology, Key Laboratory of Algebraic Lie Theory and Analysis, Ministry of
Education, Beijing 100081, China}
\email{zzh@bit.edu.cn}
\date{}
\hypersetup{
 bookmarksnumbered=true, bookmarksdepth=2,
 pdftitle={Scattering for the radial defocusing cubic Schr\"odinger equation in the homogeneous half-order Sobolev space},
 pdfauthor={Meng Chen, Jia Shen, Qingtang Su, Yifei Wu, and Zehua Zhao},
 pdfsubject={Global well-posedness and scattering at critical regularity}
}
\begin{document}
\raggedbottom
\setlength{\footskip}{25pt}

\begin{abstract}
We prove global well-posedness and scattering for the three-dimensional
defocusing cubic Schr\"odinger equation with radial data in
$\dot H^{\frac{1}{2}}(\mathbb{R}^3)$. We bound the critical Sobolev norm and the
$L^5_{t,x}$ norm of the solution in terms of the initial
$\dot H^{\frac{1}{2}}$ norm alone. For radial data this answers
Kenig-Merle's question on the boundedness of the critical norm
and settles the $H^{\frac{1}{2}}$ case of Bourgain's global existence
problem for this equation.

We subtract a small nonlinear solution and rescale the remainder
on dyadic intervals in pseudoconformal time. At the common endpoint
of two successive intervals the rescaled energy and mass decrease
by fixed factors. We add two correction terms to control the energy
increment. A second rescaling makes the energy
small but lengthens the interval. We propagate radial waves from
both endpoints and construct a nonlinear approximation for the
slow waves. The exponential decay of its cubic term in frequency
offsets the loss from time integration.
\end{abstract}

\maketitle
\tableofcontents

\section{Introduction}\label{sec:intro}

We consider the defocusing cubic nonlinear Schr\"odinger equation (NLS)
\begin{equation}\label{eq:nls}
 \begin{cases}
 (\ii\partial_t+\Delta)u=|u|^2u, &(t,x)\in\R\times\R^3,\\
 u(0)=u_0 .
 \end{cases}
\end{equation}
The scaling $u(t,x)\mapsto\lambda u(\lambda^2t,\lambda x)$,
$\lambda>0$, preserves the $\dot H^{\frac{1}{2}}(\R^3)$ norm of the
initial data. Equation~\eqref{eq:nls} is locally well-posed in this
space, and solutions with sufficiently small data are global and
scatter \cite{CW,KM,TaoBook}. At this regularity both the
mass and the energy may be infinite.

Kenig-Merle \cite{KM} proved that a solution of \eqref{eq:nls}
which remains bounded in $\dot H^{\frac{1}{2}}$ on its maximal interval
of existence is global and scatters. They asked whether this bound
holds for every $u_0\in\dot H^{\frac{1}{2}}(\R^3)$. We answer this
question affirmatively for radial data.

\begin{theorem}\label{main:thm}
Let $u_0\in\dot H^{\frac{1}{2}}(\R^3)$ be radial. Then \eqref{eq:nls} has a
unique global strong solution $u\in C(\R;\dot H^{\frac{1}{2}}(\R^3))$.
There exist $u_\pm\in\dot H^{\frac{1}{2}}(\R^3)$ such that
\[
 \lim_{t\to\pm\infty}
 \|u(t)-e^{\ii t\Delta}u_\pm\|_{\dot H^{\frac{1}{2}}}=0 .
\]
Moreover, we have
\[
 \sup_{t\in\R}\|u(t)\|_{\dot H^{\frac12}}
 +\|u\|_{L^5(\R\times\R^3)}
 \le C\big(\|u_0\|_{\dot H^{\frac12}}\big).
\]
\end{theorem}

Bourgain \cite{Bou00GAFA} asked whether local solutions of the
defocusing NLS extend globally. For \eqref{eq:nls}, Theorem~\ref{main:thm}
and persistence of $L^2$ regularity give an affirmative answer for
radial data in $H^{\frac{1}{2}}(\R^3)$.

For the power nonlinearity $|u|^pu$ in dimension $d$, the critical
exponent is $s_c=\frac{d}{2}-\frac{2}{p}$. At $s_c=0$ and $s_c=1$ the
mass and the energy, respectively, control the critical norm.
For certain energy-supercritical defocusing equations,
Merle-Rapha\"el-Rodnianski-Szeftel \cite{MRRS22annals,MRRS22invent}
constructed smooth solutions which blow up in finite time.
Equation~\eqref{eq:nls} lies in the intercritical range $0<s_c<1$.
In this case no conservation law is known to control the critical norm.

\pn{Previous results}
Ginibre-Velo \cite{GV} proved scattering in the energy space $H^1$.
Below $H^1$, Bourgain \cite{Bourgain,BourgainBook} combined
Fourier truncation with smoothing of the Duhamel term to prove global well-posedness in
$H^s$ for $s>\frac{11}{13}$. For radial data he also obtained
scattering for $s>\frac{5}{7}$ by using the Lin-Strauss Morawetz
estimate \cite{LinStrauss78}.

Colliander-Keel-Staffilani-Takaoka-Tao \cite{CKSTT02} used their
$I$-method to prove global well-posedness for $s>\frac{5}{6}$.
Combining this method with their interaction Morawetz estimate,
they obtained scattering for $s>\frac{4}{5}$ \cite{CKSTT04}.
For general data, Dodson \cite{Dodson13} used a linear--nonlinear
decomposition to obtain scattering for $s>\frac{5}{7}$.
Su \cite{Su12} combined this decomposition with a resonance
correction to the modified energy and improved the range to
$s>\frac{49}{74}$.

For radial data, Dodson \cite{Dodson19} proved global well-posedness
and scattering throughout the range $s>\frac{1}{2}$ by a long-time
Strichartz estimate at high frequencies. Recently, Su-Zhao
\cite{SuZhao} proved the same result for general data. They used
a directional interaction identity and induction on frequency to
obtain long-time bilinear estimates. Both arguments use the
gap $s-\frac{1}{2}$ in the rescaling of the modified energy.

At the critical regularity, Bourgain \cite{BourgainBook} proved
scattering for $u_0\in H^{\frac{1}{2}}(\R^3)$ with $xu_0\in L^2$.
Dodson proved global well-posedness for
$|\nabla|^{\frac{11}{7}}u_0\in L^{\frac{7}{6}}$ \cite{DodsonCritical}
and scattering for radial data in $\dot B^2_{1,1}(\R^3)$
\cite{DodsonBesov}. Shen-Wu \cite{ShenWu} proved scattering for
$u_0\in\dot H^{\frac{1}{2}}(\R^3)\cap\dot W^{s,1}(\R^3)$,
$\frac{12}{13}<s<1$.

\subsection{Outline of the proof}

By time reversal it suffices to consider $t\ge0$. We shall first
prove that $\|u\|_{L^8_tL^4_x([0,\infty))}$ is finite for each radial
datum. This gives scattering by Lemma~\ref{lem:local}. A profile
decomposition and a perturbation argument then give a bound in
terms of $\|u_0\|_{\dot H^{\frac{1}{2}}}$ alone.

The pseudoconformal identity suggests the choice of
$L^8_tL^4_x$. Indeed, for Schwartz data it gives
\[
 t^2\|u(t)\|_4^4\lesssim\|xu_0\|_2^2,\qquad
 \int_1^\infty\|u(t)\|_4^8\dd t
 \lesssim\|xu_0\|_2^4\int_1^\infty t^{-4}\dd t<\infty.
\]
In the radial Besov case, Dodson \cite{DodsonBesov} estimated
the pseudoconformal energy after subtracting a suitable free
evolution. Another motivation comes from the work of Shen-Wu
on mass-subcritical NLS. They used the pseudoconformal
transformation to prove scattering for data with fractional
spatial weights \cite{ShenWuMass} and global well-posedness for
the radial three-dimensional quadratic NLS in the critical weighted
space \cite{ShenWuQuad}. For the quadratic equation they also showed that
away from $t=0$ a weaker weight suffices for the local theory
once the free evolution is factored out.

In our problem $\|xu_0\|_2$ may be infinite. We write
\[
 u_0=\varphi+v_0,\qquad
 \varphi\in\mathcal S_{\rm rad}(\R^3),\qquad
 \|v_0\|_{\dot H^{\frac{1}{2}}}\le\delta
\]
for a small absolute constant $\delta$. Let $v$ solve
\eqref{eq:nls} with initial data $v_0$. We shall estimate the
pseudoconformal energy of $u-v$. A similar splitting into a small
solution and a remainder with finite energy was used by Dodson
\cite{DodsonWave} for the radial cubic wave equation.
Since $v$ solves the same nonlinear equation as $u$, we have
\[
 (\ii\partial_t+\Delta)(u-v)=F(u)-F(v),\qquad
 (u-v)(0)=\varphi,\qquad F(z)=|z|^2z.
\]
Every term in the expansion of $F(u)-F(v)$ contains $u-v$ or its
complex conjugate. We first take $v_0$ Schwartz and seek a bound
on $\|u\|_{L^8_tL^4_x}$ uniform in $v_0$ for fixed $\varphi$.

\pn{The rescaled energy and the mass sum}
Let $U,V$ denote the pseudoconformal transforms of $u,v$ with
$\tau=(1+t)^{-1}$. Then $(\ii\partial_\tau+\Delta)U=\tau F(U)$
on $0<\tau\le1$, and similarly for $V$.
For $h=2^{-n}$, $n\ge1$, write $\tau=hs$ on $[h,2h]$ and set
\[
 W_h(s,y)=h(U-V)(hs,\sqrt h\,y),\qquad
 V_h(s,y)=hV(hs,\sqrt h\,y),\qquad 1\le s\le2.
\]
This first rescaling removes $h$ from the equation for $W_h$, giving
\[
 (\ii\partial_s+\Delta)W_h=s\big(F(V_h+W_h)-F(V_h)\big).
\]
As $t$ increases, $s$ runs from $2$ to $1$. Put
\[
 E_h(s)=\frac{1}{2}\|\nabla W_h(s)\|_2^2+\frac{s}{4}\|W_h(s)\|_4^4,
 \qquad m_h=\sup_{1\le s\le2}\|W_h(s)\|_2^2.
\]
At the common endpoint of two consecutive intervals we have
\[
 E_{\frac{h}{2}}(2)=2^{-\frac{3}{2}}E_h(1),\qquad
 \|W_{\frac{h}{2}}(2)\|_2^2=2^{-\frac{1}{2}}\|W_h(1)\|_2^2.
\]

We use the two factors in different ways. Suppose first that
$\sup_{h,s}E_h(s)\le K$. The potential energy alone gives only
$\|(u-v)(t)\|_4^8\lesssim K^2(1+t)^{-1}$. This upper bound is
not integrable in time. Using the gradient bound instead, we
obtain by the Gagliardo--Nirenberg inequality
\[
 \|u-v\|_{L^8_tL^4_x([0,\infty))}^8
 =\sum_h\int_1^2s^4\|W_h(s)\|_4^8\dd s
 \lesssim K^3\sum_hm_h.
\]
The factor $2^{-\frac{1}{2}}$ leaves room for the mass exchanged with
$V_h$ on each interval. Indeed, the mass identity gives
\[
 \frac{7}{8}m_h\le\|W_h(2)\|_2^2+CK\|V_h\|_{L^2_sL^\infty_y}^2.
\]
Since $2^{-\frac{1}{2}}<\frac{7}{8}$, we can sum over any finite number
of consecutive intervals starting with $h=\frac{1}{2}$. The radial
endpoint estimate for $v$ then gives
\[
 \sum_hm_h\lesssim\|\varphi\|_2^2+
 K\sum_h\|V_h\|_{L^2_sL^\infty_y}^2
 \lesssim\|\varphi\|_2^2+K\delta^2.
\]
This reduces scattering to the uniform energy bound in
Proposition~\ref{pc:goal}.

The factor $2^{-\frac{3}{2}}$ allows us to control the energy
without summing the increments over $h$. For a suitable
$\sigma$ independent of $h$, Proposition~\ref{prop:increment} gives
the following estimate on $[s_0,2]\subset[1,2]$
\[
 \sup_{s_0\le s\le2}E_h(s)\le c\sigma
 \quad\Longrightarrow\quad
 \sup_{s_0\le s\le2}E_h(s)\le E_h(2)+C\delta\sigma.
\]
We fix $c$ small and take $C\delta\le\frac{c}{4}$. Since
$W_{\frac{1}{2}}(2)$ depends only on $\varphi$, we choose $\sigma$ so that
\[
 \Lambda_\varphi:=1+\|\varphi\|_2^6+E_{\frac{1}{2}}(2)
 \le\frac{1}{2}c\sigma.
\]
By continuity the energy is at most $\frac{3}{4} c\sigma$ on the first
interval. The factor $2^{-\frac{3}{2}}$ then brings it below
$\frac{1}{2} c\sigma$ at the start of the next interval.

\pn{The two energy corrections}
Consider the terms linear in $V_h$. The first variation of the
energy at $W_h$ in the direction $V_h$ is
\[
 s(V_h,F(W_h))+(\nabla V_h,\nabla W_h),
\]
where $(\cdot,\cdot)$ denotes the real $L^2$ pairing.
Related quartic corrections were used in \cite{DodsonCritical,ShenWu}.
Adding $s(V_h,F(W_h))$ to $E_h$ transfers a time derivative
from $W_h$ to $V_h$ and leaves the principal term
$s(\ii\Delta V_h,F(W_h))$.
The kinetic cross term would cancel it, but we have no uniform
$L^2$ bound for $\nabla V_h$. We shall use only part of $V_h$
in this second correction.

The quadratic phase in $V$ prevents us from transferring the
$\dot H^{\frac{1}{2}}$ bound on $v$ directly to $V_h$. We first undo
the free evolution. Up to a dilation and a phase,
$g(\tau)=e^{-\ii\tau\Delta}V(\tau)$ is the complex conjugate of
the Fourier transform of $v(t)$. In $g'(\tau)$ the derivative of the
phase cancels the linear term in the equation for
$\overline{\wh v}$. We obtain
\[
 \||x|^{\frac{1}{2}}g(\tau)\|_2=\sqrt2\|v(t)\|_{\dot H^{\frac{1}{2}}},
 \qquad
 \int_0^1\||x|^{\frac{1}{2}}g'(\tau)\|_2\dd\tau
 =\sqrt2\|F(v)\|_{L^1_t\dot H^{\frac{1}{2}}_x([0,\infty))}.
\]
These quantities are $O(\delta)$ and $O(\delta^3)$, respectively.
The first rescaling preserves the weighted norm, since
$\||y|^{\frac{1}{2}}h f(\sqrt h\,y)\|_2=\||x|^{\frac{1}{2}}f(x)\|_2$.

\pn{Recovering half a derivative}
Write $V_h(s)=e^{\ii s\Delta}[h g(hs,\sqrt h\,\cdot)]$.
For a wave of dyadic frequency $N\ge1$ observed near the origin
at $1\le s\le2$, stationary phase requires a starting radius
comparable to $N$. We therefore restrict the rescaled profile to
$|y|\ge\frac{N}{4}$ by a smooth cutoff before projecting to
frequency $N$ and applying $e^{\ii s\Delta}$. Denote the sum of
these terms by $B_h$.

In the variables of $g$ the radius and frequency are $a=N\sqrt h$
and $N^2/a$. For fixed $a$ the frequencies have bounded overlap.
In the squared $\dot H^{\frac{1}{2}}$ norm, the factor $N$ from the
derivative combines with $\sqrt h$ from rescaling to give $a$.
At each $x$ only $a\le4|x|$ occur. Since $a$ ranges over powers
of $\sqrt2$, their sum is $O(|x|)$, giving precisely the weight on $g$.
We write $g(hs)=g(1)-\int_{hs}^1g'(\tau)\dd\tau$ and apply
this estimate to $g(1)$ and $g'(\tau)$ separately. We obtain
\[
 \sum_h\mathcal D_{\frac{1}{2}}(B_h)^2\lesssim\delta^2,\qquad
 \mathcal D_\alpha(B_h)=\|B_h\|_{L^\infty_s\dot H^\alpha_y}
 +\|(\ii\partial_s+\Delta)B_h\|_{L^1_s\dot H^\alpha_y}.
\]
For the remaining part $R_h=V_h-B_h$, Lemma~\ref{pc:split} gives
$|\nabla R_h|\lesssim\delta\sqrt{\log(2+|y|)}$.
After integration by parts we need to control $W_h^2$ with this
weight. We cannot yet use the mass sum, since it depends on the
energy bound. Instead we subtract the conserved masses of $u$
and $v$. The weight on $g$ and the fractional Hardy inequality
control the cross term $(V_h,W_h)$. Under the energy assumption
this gives $\|W_h(s)\|_2^2\lesssim\sigma^{\frac{1}{3}}$, as shown
in the proof of Lemma~\ref{lem:remainder}.

\pn{The high frequency term}
We use $(\nabla P_{\le H}B_h,\nabla W_h)$ as the kinetic correction.
Since $\|\nabla W_h\|_2\lesssim\sqrt\sigma$, we can bound this
term by $C\delta\sigma$ provided
\[
 \mathcal D_1(P_{\le H}B_h)\lesssim\delta\sqrt\sigma
 \quad\text{for all }h.
\]
Bernstein's inequality gives this for $H=\sigma$. We shall need
a larger cutoff to control the contribution of $P_{>H}B_h$.

The second rescaling makes the energy small. Set
\[
 t=\sigma^2s,\qquad w(t,x)=\sigma^{-1}W_h(s,x/\sigma),\qquad
 b(t,x)=\sigma^{-1}B_h(s,x/\sigma).
\]
This divides the energy by $\sigma$ and takes $[s_0,2]$ to an
interval $I$ of length at most $\sigma^2$. We have
$\|\nabla w\|_{L^\infty_tL^2_x}+\|w\|_{L^\infty_tL^4_x}\le\eta$,
where $\eta$ is small provided $c$ is small. Write $H=8\sigma D$
with $D\ge4$ an integer to be chosen. The kinetic correction now
involves $P_{\le8D}b$. Our main task is to prove
\[
 \int_I|(\ii\Delta P_{>8D}b,F(w))|\dd t\lesssim\delta.
\]
We have only half a derivative on $b$. To use frequency separation,
write $w=p+z$ with $\supp\wh p\subset\{|\xi|\le D\}$.
Since $F(p)$ has frequencies at most $3D$, we have
\[
 (\ii\Delta P_{>8D}b,F(w))
 =-(\ii\nabla P_{>8D}b,\nabla(F(w)-F(p))).
\]
Radial smoothing bounds $r\partial_r P_{>8D}b$ in
$L^\infty_rL^2_t$ by $C\delta$. We choose $p$ so that
$|p|+|\nabla p|\lesssim\eta\langle r\rangle^{-\frac{2}{3}}$.
With $Q(r)=\min\{r^{-\frac{1}{2}},r^{-\frac{2}{3}}\}$, the radial bound
on $w$ and the product rule give
\[
 |\nabla(F(w)-F(p))|
 \lesssim\eta(|w|+|p|)Q(r)(|\nabla z|+|z|).
\]
Replacing $|w|+|p|$ by $C\eta Q$ would lead to a logarithmic
divergence at the origin, since $Q\notin L^2(0,1)$. We use
$|w|+|p|\le |z|+2|p|$ and $\langle r\rangle^{-\frac{2}{3}}\in L^2(\dd r)$.
We are thus led to estimate
\[
 \|z\|_{L^2_rL^\infty_t}+\|Q(|\nabla z|+|z|)\|_{\Ltwo}
\]
uniformly in the length of $I$. Proposition~\ref{prop:high}
bounds these norms in terms of $\eta$ and the mixed terms in
the equation for $w$. We use radial smoothing again in
Lemma~\ref{lem:pair} to control the latter.

\pn{Construction of $p$}
Frequency separation removes $F(p)$ from the energy pairing.
In the Duhamel formula for $w$, however, we have to estimate
both $F(w)-F(p)$ and $F(p)$. Passing from an $L^\infty_t$ bound
on $F(p)$ to an $L^2_t$ bound would cost a factor $|I|^{\frac{1}{2}}$.

We decompose the odd function $rw(t,|r|)$ into bands of fixed width
about $\pm j$, $j\ge0$. Denote the corresponding multipliers by
$\pi_j$. We include $\pi_0(rw)$ in $rp$ since waves in the lowest
band can move arbitrarily slowly. Their cubic interactions can
reach successively higher bands.

For $j\ge1$ the group velocity has magnitude comparable to $j$.
We have energy bounds at both endpoints of $I$. On $r>0$ we
evolve negative frequencies from the left endpoint and positive
frequencies from the right, so that both propagate toward the origin.
For an odd source $G$, consider the part of $\pi_jG$ in
$|y|\le R$, $R\ge1$. Once $j|t-s|\gg R$ the phase is nonstationary
for all $r>0$. We extend the Duhamel terms from $r>0$ by oddness
and project back to a slightly wider band. For the resulting
operator $T_j$, Lemma~\ref{propag} gives
\[
 \|T_j G(t)\|_2
 \lesssim\int_I
 \frac{\|\langle r\rangle^{\frac{4}{3}}\pi_jG(s)\|_2}
 {\langle j(t-s)\rangle^{\frac{4}{3}}}\dd s
 \lesssim\frac{1}{j}\|\langle r\rangle^{\frac{4}{3}}\pi_jG\|_{L^\infty_tL^2_r}.
\]
In Lemma~\ref{lem:approx} we use this estimate to solve
\[
 rp=\pi_0(rw)+\sum_{1\le j<D}T_j(\lambda rF(p)),
 \qquad \lambda(t)=\frac{t}{\sigma^2},
\]
by contraction, uniformly in $|I|$. Here $\lambda$ is the cubic
coefficient in the equation for $w$.
In the expansion of $rz$ the response to $\lambda rF(p)$ now
cancels for $1\le j<D$. By the product estimate above and the
summation in Lemma~\ref{lem:bandsums}, the contribution of
$F(w)-F(p)$ can be absorbed for small $\eta$. It remains to
estimate the response to $F(p)$ in the bands $j\ge D$.

Three factors in bands $m,n,k$ can reach only bands $j\le m+n+k+3$.
Thus we can distribute $2^j$ among the inputs. The factor $j$
costs one derivative, and the two undifferentiated factors supply
$\langle r\rangle^{-\frac{4}{3}}$. In this way the contraction argument
also gives
\[
 \sum_{j\ge1}j2^j
 \|\langle r\rangle^{\frac{4}{3}}\pi_j(\lambda rF(p))\|_{L^\infty_tL^2_r}
 \lesssim\eta^3.
\]
By \eqref{band:two}, we can bound the contribution of the omitted
bands by the same sum over $j\ge D$ with $j2^j$ replaced by
$\sqrt{j|I|}$. The exponential weight absorbs this loss, since
\[
 \sup_{j\ge D}\frac{\sqrt{j|I|}}{j2^j}
 \le\frac{\sigma}{2^D\sqrt D}
 =\frac{1}{\sqrt D}\qquad\text{if }\sigma=2^D.
\]

\pn{Choice of a common cutoff}
Thus $H=8\sigma\log_2\sigma$ suffices for the high frequencies.
At this cutoff Bernstein's inequality loses a factor
$\sqrt{\log\sigma}$ in the kinetic correction.
There is no uniform rate of decay for the frequency tails of
$v_0$ in $\dot H^{\frac{1}{2}}$. Instead, we choose $\sigma$ and $H$
together. For $H_j=8j2^j$ we show in Lemma~\ref{pc:split} that
\[
 \sum_{j\ge1}\frac{1}{H_j}\sum_h
 \mathcal D_1(P_{\le H_j}B_h)^2
 \lesssim\sum_h\mathcal D_{\frac{1}{2}}(B_h)^2\lesssim\delta^2.
\]
For any integer $D_0\ge4$ we average over $D_0\le j<2D_0$.
This gives a single $D$ in this range such that, with $\sigma=2^D$,
\[
 \sum_h\mathcal D_1(P_{\le8\sigma D}B_h)^2
 \lesssim\frac{H_D}{D_0}\delta^2\lesssim\sigma\delta^2.
\]
The same cutoff works for every $h$. To start the energy induction
we take the least integer $D_0\ge4$ with $2^{D_0}\ge\frac{2}{c}\Lambda_\varphi$.
Although $D$ may depend on $v_0$, the bound
$\sigma<2^{2D_0}\lesssim\Lambda_\varphi^2$ is uniform in $v_0$.

\pn{Organization}
In Section~\ref{sec:scattering} we deduce Theorem~\ref{main:thm}
from a uniform bound on the rescaled energy and choose the common
cutoff. In Section~\ref{work:section} we prove the energy bound,
assuming the decomposition of Proposition~\ref{prop:high}.
We prove this decomposition in Section~\ref{sec:high}.

\Needspace{8\baselineskip}
\subsection{Notation and preliminary estimates}\label{sec:local}

We realize $\dot H^{\frac{1}{2}}(\R^3)$ in $L^3(\R^3)$ and use the
unitary Fourier transform. Write $|\nabla|=(-\Delta)^{\frac{1}{2}}$,
$D_r=-\ii\partial_r$ and $\langle x\rangle=(1+|x|^2)^{\frac{1}{2}}$.
We use the notation
\[
 F(z):=|z|^2z,\quad S(t):=e^{\ii t\Delta},\quad S_1(t):=e^{\ii t\partial_r^2},\quad
 (f,g):=\Ren\int f\bar g\dd x .
\]
Write $r=|x|$ in radial coordinates. For a radial function $f$ set
$U_f(r)=rf(|r|)$ on $\R$. Spatial norms of $f$ are taken with
respect to $\dd x$ unless otherwise indicated. The subscript $r$
denotes integration with respect to $\dd r$. With the phase $e^{-\ii x\cdot\xi}$, the radial
Fourier formula gives $\wh{U_f}(\rho)=-\ii\rho\,\wh f(|\rho|)$,
first for Schwartz functions and then by density in $L^2$.
Thus for bounded radial multipliers we have
\begin{equation}\label{rad:profile}
 U_{b(|\nabla|)f}=b(|D_r|)U_f,\qquad
 \|f\|_{L^2(\R^3)}^2=2\pi\|U_f\|_{L^2(\R)}^2 .
\end{equation}
The map $f\mapsto U_f$ takes radial $L^2(\R^3)$ onto odd $L^2(\R)$.
It also identifies radial $H^1$ with odd $H^1$, since
$\|\nabla f\|_2^2=2\pi\|\partial_r U_f\|_2^2$. In particular,
$U_{\Delta f}=\partial_r^2 U_f$ for radial $f\in H^2$.
For $K>0$ the cutoff $P_{\le K}$ has symbol $\vartheta\big(\frac{|\xi|}{K}\big)$,
where $\vartheta$ is smooth, takes values in $[0,1]$, equals one on
$[0,1]$ and vanishes on $[2,\infty)$.
Set $P_{>K}=1-P_{\le K}$. We use the same multipliers on the line.
For $N>0$ set $P_N=P_{\le N}-P_{\le \frac{N}{2}}$.
The smooth cutoffs $\pi_j$ to bands of fixed width are defined in
Section~\ref{sec:bands}. Dyadic frequencies $N$ range over $2^\Z$, unless otherwise indicated.
Implicit constants may depend on these cutoffs.

\pn{Radial estimates}
For radial $f\in\dot H^1(\R^3)\cap L^4(\R^3)$ and $r>0$,
the Cauchy--Schwarz inequality gives
\begin{equation}\label{radbound}
 \begin{aligned}
 r|f(r)|^2
 &\le\int_r^\infty |f'(\rho)|^2\rho^2\dd\rho
 \lesssim\|\nabla f\|_2^2,\\
 r^2|f(r)|^3
 &\le3\int_r^\infty |f(\rho)|^2|f'(\rho)|\rho^2\dd\rho
 \lesssim\|\nabla f\|_2\|f\|_4^2.
 \end{aligned}
\end{equation}
We shall use the one-dimensional smoothing estimate
\cite[Theorem~2.1]{KPV}
\begin{equation}\label{line:smoothing}
 \|S_1(t)g\|_{L^\infty_rL^2_t}
 \lesssim\|g\|_{\dot H^{-\frac12}(\R)}.
\end{equation}
For radial $f\in\mathcal S(\R^3)$, since $[S_1(t)U_f](0)=0$,
\eqref{rad:profile} and \eqref{line:smoothing} give
\begin{equation}\label{rad:smoothing}
 \begin{aligned}
 \|r\partial_r S(t)f\|_{L^\infty_rL^2_t}
 &=\left\|\partial_r S_1(t)U_f
 -\int_0^1[\partial_r S_1(t)U_f](\theta r)\dd\theta
 \right\|_{L^\infty_rL^2_t}\\
 &\lesssim\|\partial_r S_1(t)U_f\|_{L^\infty_rL^2_t}
 \lesssim\|U_f\|_{\dot H^{\frac12}(\R)}
 \lesssim\|f\|_{\dot H^{\frac12}(\R^3)}.
 \end{aligned}
\end{equation}
By density, \eqref{rad:smoothing} holds for all radial
$f\in\dot H^{\frac12}(\R^3)$.

\pn{The spacetime criterion}
By a strong solution on $J$ we mean a function
$u\in C(J;\dot H^{\frac12}(\R^3))$ satisfying the Duhamel formula
with $|\nabla|^{\frac12}u\in L^2_{t,\mathrm{loc}}(J;L^6_x)$.
On compact intervals this is equivalent to the solution class
in \cite{KM}. Indeed, interpolation gives
$|\nabla|^{\frac{1}{2}}u\in L^5_tL^{\frac{30}{11}}_x$. Conversely, this last bound
and Sobolev embedding give $u\in L^5_{t,x}$ and hence
$|\nabla|^{\frac{1}{2}}F(u)\in L^{\frac{5}{3}}_tL^{\frac{30}{23}}_x$ by the fractional
product rule. The Strichartz estimate with the admissible pairs
$\big(\frac{5}{2},\frac{30}{7}\big)$ and $(2,6)$ recovers the endpoint norm.

For any interval $J$ put
\[
 \mathcal B_J(u):=\|u\|_{L^8_tL^4_x(J\times\R^3)}+\||\nabla|^{\frac{1}{2}}u\|_{L^{\frac{8}{3}}_tL^4_x(J)} .
\]
Both terms are locally finite by interpolation and the embedding
$\dot W^{\frac{1}{2},\frac{12}{5}}\subset L^4$.

\Needspace{10\baselineskip}
\begin{lemma}[Bounds in terms of the spacetime norm]\label{lem:local}
Suppose $u$ is a strong solution on $J$, $a\in J$ and
$\|u(a)\|_{\dot H^{\frac{1}{2}}}+\|u\|_{L^8_tL^4_x(J\times\R^3)}\le A$. Then
\begin{equation}\label{local:bound}
 \|u\|_{L^\infty_t\dot H^{\frac{1}{2}}_x(J)}+
 \||\nabla|^{\frac{1}{2}}u\|_{L^2_tL^6_x(J)}+
 \mathcal B_J(u)+\|u\|_{L^5_{t,x}(J)}\le C(A).
\end{equation}
The solution extends across each finite endpoint of $J$ and
scatters at each infinite endpoint.
\end{lemma}
\begin{proof}
On a subinterval $K$ the fractional product rule gives
\begin{equation}\label{local:product}
    \||\nabla|^{\frac{1}{2}}F(u)\|_{L^{\frac{8}{5}}_tL^{\frac{4}{3}}_x(K)}
 \lesssim\|u\|_{L^8_tL^4_x(K\times\R^3)}^2\||\nabla|^{\frac{1}{2}}u\|_{L^{\frac{8}{3}}_tL^4_x(K)}.
\end{equation}
Here we put the differentiated factor in
$L^{\frac{8}{3}}_tL^4_x$ and the other two in $L^8_tL^4_x(K\times\R^3)$.

Starting from $a$ in either direction, divide $J$ into $O_A(1)$
intervals $K$ with $\|u\|_{L^8_tL^4_x(K\times\R^3)}\le\eps$. Let $b$ be the endpoint
nearer to $a$. By Strichartz \cite{KT} and \eqref{local:product},
\[
 \|u\|_{L^\infty_t\dot H^{\frac{1}{2}}_x(K)}
 +\||\nabla|^{\frac{1}{2}}u\|_{L^2_tL^6_x(K)}+\mathcal B_K(u)
 \le C\|u(b)\|_{\dot H^{\frac{1}{2}}}+C\eps^2\mathcal B_K(u).
\]
Here and below we first work on compact subintervals starting at
$b$. Take $C\eps^2\le\frac{1}{2}$, exhaust $K$ and iterate. Interpolation
and Sobolev embedding give the $L^5_{t,x}$ bound. By dual Strichartz
and \eqref{local:product}, $S(-t)u(t)$ has a limit in $\dot H^{\frac{1}{2}}$
at each endpoint. This proves the continuation and scattering assertions.
\end{proof}

\pn{Estimates for the small solution}
On a time interval $J$ write
\[
 \mathcal D_a(f)=\mathcal D_a(f;J):=\|f\|_{L^\infty_t\dot H^a_x}+
                  \|(\Sch)f\|_{L^1_t\dot H^a_x}
\]
and use the same notation with other space and time variables.
If $v$ is a radial solution with $\eps=\|v(0)\|_{\dot H^{\frac{1}{2}}}$
sufficiently small, then on the whole line
\begin{equation}\label{mass:small-data}
 \|v\|_{L^\infty_t\dot H^{\frac{1}{2}}_x}+\|v\|_{L^8_tL^4_x(\R\times\R^3)}
 +\|v\|_{L^4_tL^6_x}+\||\nabla|^{\frac{1}{2}}v\|_{L^2_tL^6_x}
 \lesssim\eps,\qquad
 \|F(v)\|_{L^1_t\dot H^{\frac{1}{2}}_x}\lesssim\eps^3.
\end{equation}
Indeed, on compact intervals $J$ starting at zero, Strichartz and
\eqref{local:product} give
$\mathcal B_J(v)\le C\eps+C\mathcal B_J(v)^3$.
By continuity, $\mathcal B_J(v)\lesssim\eps$. Lemma~\ref{lem:local}
gives global existence. Strichartz with $(\infty,2)$, $(4,3)$ and
$(2,6)$, followed by Sobolev embedding, gives the first bound.
For the second use
\[
 \|F(v)\|_{L^1_t\dot H^{\frac{1}{2}}_x}\lesssim
 \|v\|_{L^4_tL^6_x}^2\||\nabla|^{\frac{1}{2}}v\|_{L^2_tL^6_x}.
\]
For radial data the angular $L^2$ norm is a constant multiple of
the absolute value. Taking $d=3$, $a=2$ and angular order zero in
\cite[Theorem~1.2(1)]{GLNY} gives
$\|S(t)f\|_{L^2_tL^\infty_x}\lesssim\|f\|_{\dot H^{\frac{1}{2}}}$
for radial $f$. By Duhamel and Minkowski,
\begin{equation}\label{radend}
 \|v\|_{L^2_tL^\infty_x}\lesssim\mathcal D_{\frac{1}{2}}(v)\lesssim\eps .
\end{equation}
For Schwartz data, the energy space theory and persistence of
regularity give global smooth solutions \cite{TaoBook}. They remain
Schwartz on compact time intervals. Indeed, $[\Delta,x^\alpha]\partial^\beta$
has total order at most $|\alpha|+|\beta|$ in $x$ and $\partial$.
In $x^\alpha\partial^\beta F(u)$ put the weight on one factor in $L^2$
and use higher Sobolev norms for the other two. Gronwall's inequality,
first with truncated weights, gives the claim.

\section{Reduction to a uniform energy bound}\label{sec:scattering}

In this section, we reduce Theorem~\ref{main:thm} to
Proposition~\ref{pc:goal}. Let $\delta>0$ be sufficiently small.
We first consider solutions $u,v$ of \eqref{eq:nls} with initial data
\[
 u(0)=\varphi+v_0,\qquad v(0)=v_0,\qquad
 \varphi,v_0\in\mathcal S_{\rm rad}(\R^3),\qquad
 \|v_0\|_{\dot H^{\frac{1}{2}}}\le\delta.
\]
For fixed $\varphi$ we use a uniform bound on the rescaled energy of $u-v$ to prove
\[
 \|u\|_{L^8_tL_x^4([0,\infty))}\le C(\varphi).
\]
By approximation, we obtain scattering for general radial data.
In Section~\ref{sec:uniform} we use a profile decomposition
to obtain a bound in terms of $\|u(0)\|_{\dot H^{\frac12}}$.
In Section~\ref{sec:cut} we choose a common frequency cutoff for
the energy estimates on all the dyadic intervals.

\subsection{The rescaled equation and the mass sum}\label{sec:masssum}

For $\tau=(1+t)^{-1}\in(0,1]$, we define
\[
 V(\tau,x):=(\ii\tau)^{-\frac{3}{2}}
 e^{\frac{\ii|x|^2}{4\tau}}
 \overline{v\left(\frac{1}{\tau}-1,\frac{x}{\tau}\right)}.
\]
By direct computation, we have
\[
 (\ii\partial_\tau+\Delta)V=\tau F(V).
\]
For $h=2^{-n}$, $n\ge1$, and $\tau\in[h,2h]$, we set
\[
 s=\frac{\tau}{h}\in[1,2],\qquad
 t=\frac{1}{hs}-1\in I_h:=
 \left[\frac{1}{2h}-1,\frac{1}{h}-1\right],\qquad
 x=\frac{y}{\sqrt h\,s}.
\]
Let $f=u-v$. We define
\begin{equation}\label{eq:variable-change}
     \begin{aligned}
 V_h(s,y):=hV(hs,\sqrt h\,y)
 =\frac{e^{\frac{\ii|y|^2}{4s}}}
 {\sqrt h\,(\ii s)^{\frac{3}{2}}}\overline{v(t,x)},\qquad
 W_h(s,y):=
 \frac{e^{\frac{\ii|y|^2}{4s}}}
 {\sqrt h\,(\ii s)^{\frac{3}{2}}}\overline{f(t,x)}.
 \end{aligned}
\end{equation}
In particular,
\[
 \|W_h(s)\|_p=h^{\frac{3}{2p}-\frac12}s^{\frac3p-\frac32}\|f(t)\|_p,
 \qquad \left|\frac{\dd t}{\dd s}\right|=\frac{1}{hs^2}.
\]
The same norm identity holds for $V_h$ and $v$.
By the equations for $u$ and $v$, we obtain
\begin{equation}\label{pc:Weq}
 \begin{aligned}
 (\ii\partial_s+\Delta_y)V_h=sF(V_h),\qquad
 (\ii\partial_s+\Delta_y)W_h
 =s\big(F(V_h+W_h)-F(V_h)\big).
 \end{aligned}
\end{equation}
Since $f(0)=\varphi$, we have
\[
 W_{\frac{1}{2}}(2,y)
 =\frac{\ii^{-\frac{3}{2}}}{2}
 e^{\frac{\ii|y|^2}{8}}
 \overline{\varphi\left(\frac{y}{\sqrt2}\right)}.
\]

Let $\nu_h:=\|V_h\|_{L^2_sL^\infty_y([1,2])}$. Since $h(1+t)=s^{-1}\le1$,
Sobolev embedding, \eqref{mass:small-data} and \eqref{radend} give
\begin{equation}\label{pc:nu}
 \begin{aligned}
 \sup_{h,s}\|V_h(s)\|_3
\le\sup_{t\ge0}\|v(t)\|_3\lesssim\sup_{t\ge0}
\|v(t)\|_{\dot H^{\frac{1}{2}}}
\lesssim\|v_0\|_{\dot H^{\frac{1}{2}}}&\le\delta,\\
 \sum_h\nu_h^2
=\sum_h\int_{I_h}h(1+t)\|v(t)\|_\infty^2\dd t
 \le\|v\|_{L^2_tL^\infty_x([0,\infty))}^2&\lesssim\delta^2.
 \end{aligned}
\end{equation}

We define the rescaled energy by
\begin{equation}\label{pc:energy}
 E_h(s):=\frac{1}{2}\|\nabla W_h(s)\|_2^2
 +\frac{s}{4}\|W_h(s)\|_4^4.
\end{equation}
Since $W_{\frac{h}{2}}(2,y)
=\frac{1}{2}W_h(1,\frac{y}{\sqrt2})$, we have
\begin{equation}\label{pc:transition}
 \|W_{\frac{h}{2}}(2)\|_2^2
 =2^{-\frac{1}{2}}\|W_h(1)\|_2^2,\qquad
 E_{\frac{h}{2}}(2)=2^{-\frac{3}{2}}E_h(1).
\end{equation}
We prove the following proposition in Section~\ref{work:section}.

\begin{proposition}[Uniform energy bound]\label{pc:goal}
For $\delta$ sufficiently small we have
\begin{equation}\label{pc:target}
 \sup_h\sup_{1\le s\le2} E_h(s)\le K:=C\Lambda_\varphi^2,\qquad
 \Lambda_\varphi:=1+\|\varphi\|_2^6+E_{\frac{1}{2}}(2).
\end{equation}
\end{proposition}

\begin{proof}[Scattering assuming Proposition~\ref{pc:goal}]
Let $m_h=\sup_{1\le s\le2}\|W_h(s)\|_2^2$. By \eqref{eq:variable-change},
the Gagliardo--Nirenberg inequality and \eqref{pc:target}, we obtain
\[
 \|f\|_{L^8_tL^4_x([0,\infty))}^8
 =\sum_h\int_1^2s^4\|W_h(s)\|_4^8\dd s
 \lesssim K^3\sum_h m_h.
\]
In differentiating $\|W_h(s)\|_2^2$, the terms $F(W_h)$ and
$2|V_h|^2W_h$ make no contribution. By \eqref{pc:Weq},
H\"older's inequality, \eqref{pc:nu} and \eqref{pc:target}, we have
\[
 \begin{aligned}
 \left|\frac{\dd}{\dd s}\|W_h(s)\|_2^2 \right|
 &\lesssim\int_{\R^3}(|V_h||W_h|^3+|V_h|^2|W_h|^2)\dd y\\
 &\le C\|V_h\|_\infty\|W_h\|_2
 \big(\|W_h\|_4^2+\|V_h\|_3\|W_h\|_6\big)
 \lesssim K^{\frac12}\|V_h\|_\infty \|W_h(s)\|_2.
 \end{aligned}
\]
Integrating from $s$ to $2$ and taking the supremum in $s$, we obtain
\[
 m_h\le\|W_h(2)\|_2^2+CK^{\frac12}\nu_h m_h^{\frac12}
 \le\|W_h(2)\|_2^2+\frac18m_h+CK\nu_h^2.
\]
By the initial condition and \eqref{pc:transition},
$\|W_{\frac12}(2)\|_2^2=2^{-\frac12}\|\varphi\|_2^2$ and
$\|W_{h/2}(2)\|_2^2\le 2^{-\frac12}m_h$. Hence for each $M\ge1$,
\[
 \frac78\sum_{n=1}^M m_{2^{-n}}
 \le 2^{-\frac12}\left(\|\varphi\|_2^2+
 \sum_{n=1}^{M-1}m_{2^{-n}}\right)+CK\sum_{n=1}^M\nu_{2^{-n}}^2.
\]
Since $2^{-\frac12}<\frac78$, we can absorb the mass sum on the right.
Letting $M\to\infty$ and using \eqref{pc:nu}, we obtain
\[
 \sum_h m_h\lesssim\|\varphi\|_2^2+K\delta^2.
\]
Since $u=v+f$, it follows from \eqref{mass:small-data} that
\[
 \|u\|_{L_t^8L_x^4([0,\infty))}^8
 \lesssim\delta^8+K^3\big(\|\varphi\|_2^2+K\delta^2\big)
 \le C(\Lambda_\varphi).
\]

Let $u_0\in\dot H^{\frac12}(\R^3)$ be radial.
Choose $\varphi\in\mathcal S_{\rm rad}(\R^3)$ such that \(\|u_0-\varphi\|_{\dot H^{\frac12}}<\frac{\delta}{2}\).
Take $v_0^{(k)}\in\mathcal S_{\rm rad}(\R^3)$ such that \( \|u_0-\varphi-v_0^{(k)}\|_{\dot H^{\frac12}}\to0\) and \(\|v_0^{(k)}\|_{\dot H^{\frac12}}\le\delta\).
Let $u^{(k)}$ solve \eqref{eq:nls} with initial data
$\varphi+v_0^{(k)}$. Since $\varphi$ is fixed, we have
\[
 \sup_k\|u^{(k)}\|_{L_t^8L_x^4([0,\infty))}^8
 \le C(\Lambda_\varphi).
\]
Let $u$ solve \eqref{eq:nls} with $u(0)=u_0$
on its maximal forward interval $[0,T_+)$.
For $0<T<T_+$, continuous dependence and Sobolev embedding give
$u^{(k)}\to u$ in $L^\infty_tL^3_x([0,T])$. Interpolating with
the uniform $L^5_{t,x}$ bound from Lemma~\ref{lem:local}, we obtain
$u^{(k)}\to u$ in $L^8_tL^4_x([0,T])$. Thus
\begin{equation}\label{eq:depend-on-phi-bound}
     \begin{aligned}
 \|u\|_{L_t^8L_x^4([0,T_+))}^8
 =\sup_{0<T<T_+}\lim_{k\to\infty}
 \|u^{(k)}\|_{L_t^8L_x^4([0,T])}^8\le\sup_k\|u^{(k)}\|_{L_t^8L_x^4([0,\infty))}^8
 \le C(\Lambda_\varphi).
 \end{aligned}
\end{equation}
By Lemma~\ref{lem:local}, $T_+=\infty$ and $u$ scatters
forward in time. Time reversal gives global existence
and scattering backward in time.
\end{proof}

\subsection{The uniform spacetime bound}\label{sec:uniform}

The bound in \eqref{eq:depend-on-phi-bound} depends on the choice of
$\varphi$. We use a profile decomposition as in \cite{Keraani,KM}
to obtain a bound in terms of $\|u_0\|_{\dot H^{\frac12}}$ alone.

\begin{proof}[Proof of Theorem~\ref{main:thm} assuming
Proposition~\ref{pc:goal}]
It suffices to bound the $L^8_tL^4_x$ norm on $[0,\infty)$.
Suppose to the contrary that there are radial solutions $u_n$
of \eqref{eq:nls} with initial data $f_n$ such that
\[
 \sup_n\|f_n\|_{\dot H^{\frac12}}\le M_0<\infty,\qquad
 \|u_n\|_{L^8_tL^4_x([0,\infty))}\to\infty.
\]
Set $g_n=|\nabla|^{\frac12}f_n$, so that $\|g_n\|_2\le M_0$.
We apply the radial profile decomposition of Tao-Vi\c san-Zhang
\cite[Theorem~7.3]{TVZ} to $g_n$. Passing to a subsequence,
we have for every $k\ge1$
\begin{equation}\label{eq:g-decomposition}
 g_n(x)=\sum_{j\le k}
 \frac{e^{\ii\theta_{j,n}}}{\lambda_{j,n}^{\frac32}}
 [S(s_{j,n})\psi^j]\left(\frac{x}{\lambda_{j,n}}\right)
 +w_n^k(x),\qquad s_{j,n}=-\frac{t_{j,n}}{\lambda_{j,n}^2},
\end{equation}
where $\lambda_{j,n}>0$ and $\psi^j,w_n^k\in L^2_{\rm rad}(\R^3)$.
Moreover, we have
\[
 \sum_{j\le k}\|\psi^j\|_2^2+\|w_n^k\|_2^2
 =\|g_n\|_2^2+o_n(1),\qquad
 \lim_{k\to\infty}\limsup_{n\to\infty}
 \|S(t)w_n^k\|_{L^{\frac{10}{3}}_{t,x}}=0.
\]
Under the free evolution $S(t)$, the time $s_{j,n}$ in
\eqref{eq:g-decomposition} becomes $(t-t_{j,n})/\lambda_{j,n}^2$.
In the coordinates of the $i$th profile, the $j$th has scale
$\lambda_{j,n}/\lambda_{i,n}$ and time center
$(t_{j,n}-t_{i,n})/\lambda_{i,n}^2$. For comparable scales, orthogonality forces
this center to leave every bounded interval. Thus for $i\ne j$,
\begin{equation}\label{eq:parameter-relation}
 \frac{\lambda_{i,n}}{\lambda_{j,n}}
 +\frac{\lambda_{j,n}}{\lambda_{i,n}}
 +\frac{|t_{i,n}-t_{j,n}|}{\lambda_{i,n}\lambda_{j,n}}
 \to\infty.
\end{equation}
This decomposition, including \eqref{eq:parameter-relation}, also follows from
\cite[Theorem~3.4 and Proposition~3.21]{IKN} applied to $(g_n,0)$ with $\kappa=1$.

Let $\phi^j=|\nabla|^{-\frac12}\psi^j$ and
$r_n^k=|\nabla|^{-\frac12}w_n^k$. Applying $|\nabla|^{-\frac12}$
to \eqref{eq:g-decomposition}, we obtain
\[
 f_n(x)=\sum_{j\le k}
 \frac{e^{\ii\theta_{j,n}}}{\lambda_{j,n}}
 [S(s_{j,n})\phi^j]\left(\frac{x}{\lambda_{j,n}}\right)
 +r_n^k(x),\qquad
 \sum_j\|\phi^j\|_{\dot H^{\frac12}}^2\le M_0^2.
\]
By Sobolev embedding and interpolation, we have
\[
 \|S(t)r_n^k\|_{L^8_tL^4_x}
 \lesssim\|S(t)w_n^k\|_{L^8_tL^{\frac{12}{5}}_x}
 \le\|S(t)w_n^k\|_{L^{\frac{10}{3}}_{t,x}}^{\frac{5}{12}}
 \|w_n^k\|_2^{\frac{7}{12}}.
\]
Since $\limsup_{n\to\infty}\|w_n^k\|_2\le M_0$ for every $k$,
we obtain
\[
 \lim_{k\to\infty}\limsup_{n\to\infty}
 \|S(t)r_n^k\|_{L^8_tL^4_x}=0.
\]

Passing to a diagonal subsequence, we may assume that
$s_{j,n}\to s_j\in[-\infty,\infty]$ for each $j$.
By Kenig-Merle \cite{KM}, there is a unique nonlinear profile $u^j$
solving \eqref{eq:nls} with
\[
 \|u^j(s_{j,n})-S(s_{j,n})\phi^j\|_{\dot H^{\frac12}}\to0.
\]
If $s_j\in\R$, then $u^j(s_j)=S(s_j)\phi^j$. If $s_j=\pm\infty$,
$u^j$ scatters to $S(t)\phi^j$ as $t\to\pm\infty$, respectively.
Each $u^j$ is radial by uniqueness. Applying the result of
Section~\ref{sec:masssum} at a finite time in its lifespan, we see
that $u^j$ is global and $\|u^j\|_{L^8_tL^4_x(\R)}<\infty$.

Since $\|\phi^j\|_{\dot H^{\frac12}}\to0$, for each sufficiently
large $j$ we may apply \eqref{mass:small-data} at time $s_{j,n}$ for
all large $n$. Letting $n\to\infty$, we obtain
\[
 \|u^j\|_{L^8_tL^4_x}
 \lesssim\lim_{n\to\infty}\|u^j(s_{j,n})\|_{\dot H^{\frac12}}
 =\|\phi^j\|_{\dot H^{\frac12}}.
\]
It follows that $B^2:=1+\sum_j\|u^j\|_{L^8_tL^4_x}^2<\infty$.
We set
\[
 u_{j,n}(t,x):=
 \frac{e^{\ii\theta_{j,n}}}{\lambda_{j,n}}
 u^j\left(\frac{t-t_{j,n}}{\lambda_{j,n}^2},
 \frac{x}{\lambda_{j,n}}\right),\qquad
 U_n^k:=\sum_{j\le k}u_{j,n}.
\]
For $i\ne j$, we claim that
\[
 \|u_{i,n}u_{j,n}\|_{L^4_tL^2_x}\to0.
\]
By scaling, $\|u_{j,n}\|_{L^8_tL^4_x}=\|u^j\|_{L^8_tL^4_x}$.
Thus by H\"older's inequality and density, it suffices to prove the
claim with $u^i,u^j$ replaced by $v^i,v^j\in C_0^\infty(\R\times\R^3)$.
Denote the corresponding rescalings by $v_{i,n},v_{j,n}$. We have
\[
 \|v_{i,n}v_{j,n}\|_{L^4_tL^2_x}
 \le\|v_{i,n}\|_{L^4_tL^2_x}\|v_{j,n}\|_{L^\infty_{t,x}}
 =\frac{\lambda_{i,n}}{\lambda_{j,n}}
 \|v^i\|_{L^4_tL^2_x}\|v^j\|_{L^\infty_{t,x}}.
\]
The same estimate holds with $i$ and $j$ interchanged.
If the product is nonzero, the time supports intersect, so
$|t_{i,n}-t_{j,n}|\lesssim_{v^i,v^j}\lambda_{i,n}^2+\lambda_{j,n}^2$.
It follows that
\[
 \|v_{i,n}v_{j,n}\|_{L^4_tL^2_x}
 \lesssim_{v^i,v^j}
 \frac{\lambda_{i,n}\lambda_{j,n}}
 {\lambda_{i,n}^2+\lambda_{j,n}^2+|t_{i,n}-t_{j,n}|}\to0
\]
by \eqref{eq:parameter-relation}. This proves the claim.

Since each $u_{j,n}$ solves \eqref{eq:nls}, we have
\[
 e_n^k:=(\ii\partial_t+\Delta)U_n^k-F(U_n^k)
 =\sum_{j\le k}F(u_{j,n})-F(U_n^k).
\]
For fixed $k$, expanding $|U_n^k|^2$ and $F(U_n^k)$ and
applying H\"older's inequality, we obtain
\[
 \begin{aligned}
 \|U_n^k\|_{L^8_tL^4_x}^2
 &\le\sum_{j\le k}\|u^j\|_{L^8_tL^4_x}^2
 +2\sum_{i<j\le k}\|u_{i,n}u_{j,n}\|_{L^4_tL^2_x}
 \le B^2-1+o_n(1),\\
 \|e_n^k\|_{L^{\frac83}_tL^{\frac43}_x}
 &\lesssim\sum_{i<j\le k}\|u_{i,n}u_{j,n}\|_{L^4_tL^2_x}
 \sum_{\ell\le k}\|u^\ell\|_{L^8_tL^4_x}\to0.
 \end{aligned}
\]
By the decomposition of $f_n$ and scaling, we also have
\[
 \|f_n-U_n^k(0)-r_n^k\|_{\dot H^{\frac12}}
 \le\sum_{j\le k}
 \|S(s_{j,n})\phi^j-u^j(s_{j,n})\|_{\dot H^{\frac12}}\to0.
\]
By the Strichartz estimate and Sobolev embedding, we obtain
\[
 \gamma_n^k:=
 \|S(t)(f_n-U_n^k(0))\|_{L^8_tL^4_x}
 +\|e_n^k\|_{L^{\frac83}_tL^{\frac43}_x}
 \le\|S(t)r_n^k\|_{L^8_tL^4_x}+o_n(1).
\]
In particular, $\lim_{k\to\infty}\limsup_{n\to\infty}\gamma_n^k=0$.

For fixed $k$ and large $n$, write $U=U_n^k$ and $d=u_n-U$.
We have $\|U\|_{L^8_tL^4_x}\le B$. Fix a small absolute constant
$\eps>0$ and divide $[0,\infty)$ into $O_B(1)$ intervals $[a,b)$
with $\|U\|_{L^8_tL^4_x([a,b))}\le\eps$.

On each interval we write Duhamel's formula from time zero.
Thus the initial error enters only through $S(t)d(0)$ in $L^8_tL^4_x$.
Put $A(T)=\|d\|_{L^8_tL^4_x([0,T])}$. The $L^{\frac43}_x\to L^4_x$
dispersive estimate with decay $|t|^{-\frac34}$ and the
Hardy--Littlewood--Sobolev inequality in time give (see also \cite{Foschi})
\[
 A(T)\lesssim\gamma_n^k+
 \|F(U+d)-F(U)\|_{L^{\frac83}_tL^{\frac43}_x([0,T])}.
\]
Since $|F(U+d)-F(U)|\lesssim |U|^2|d|+|d|^3$, for $a\le T<b$
we split the first term at $a$ and apply H\"older's inequality to get
\[
 \begin{aligned}
 A(T)&\lesssim\gamma_n^k+
 \|U\|_{L^8_tL^4_x([0,a])}^2 A(a)
 +\|U\|_{L^8_tL^4_x([a,T])}^2 A(T)+A(T)^3\\
 &\le\gamma_n^k+B^2A(a)+\big(\eps^2+A(T)^2\big)A(T).
 \end{aligned}
\]
As long as $A(T)\le\eps$, we can absorb the last term by taking
$\eps$ sufficiently small. This gives
\[
 A(T)\le C\big(\gamma_n^k+B^2A(a)\big).
\]
Since $A$ is nondecreasing and $A(0)=0$, iteration over the intervals
up to $T$ gives $A(T)\le C(B)\gamma_n^k$. Taking $k$ large and then
$n$ large, we have $C(B)\gamma_n^k\le\frac{\eps}{2}$. By continuity,
$A(T)\le\frac{\eps}{2}$ for all $T>0$. Letting $T\to\infty$, we obtain
\[
 \|u_n\|_{L^8_tL^4_x([0,\infty))}
 \le\|U_n^k\|_{L^8_tL^4_x}
 +\|d\|_{L^8_tL^4_x([0,\infty))}
 \le B+\frac{\eps}{2},
\]
which contradicts the choice of $u_n$.
Time reversal and Lemma~\ref{lem:local} complete the proof.
\end{proof}

\subsection{Choice of a common frequency cutoff}\label{sec:cut}

We return to the Schwartz data at the beginning of this section.
For Proposition~\ref{pc:goal} we estimate one part of $\nabla V_h$
pointwise and choose a common frequency cutoff for the other.

\begin{lemma}[Decomposition of $V_h$]\label{pc:split}
For each $h$ there are $B_h,R_h\in C^\infty([1,2];\mathcal S_{\rm rad}(\R^3))$
with $V_h=B_h+R_h$ and
\begin{equation}\label{pc:br}
 \sum_h\mathcal D_{\frac{1}{2}}(B_h)^2\lesssim\delta^2,\qquad
 |\nabla R_h(s,y)|\lesssim\delta\sqrt{\log(2+|y|)}
 \lesssim\delta\av y^{\frac{1}{3}}.
\end{equation}
For each integer $D_0\ge4$ we can choose an integer $D$ such that
\begin{equation}\label{pc:cut}
 D_0\le D<2D_0,\qquad
 \sum_h\mathcal D_1(P_{\le8\sigma D}B_h)^2\lesssim\delta^2\sigma,
 \qquad \sigma=2^D.
\end{equation}
\end{lemma}

\begin{proof}
Let $g(\tau)=S(-\tau)V(\tau)$ and $t=\tau^{-1}-1$.
Substituting $y=\tau z$ in the integral
for $g(\tau,x)$, we obtain
\[
 \begin{aligned}
 g(\tau,x)
 &=(4\pi)^{-\frac{3}{2}}e^{-\frac{\ii|x|^2}{4\tau}}
 \int_{\R^3}e^{\frac{\ii x\cdot z}{2}}
 \overline{v(t,z)}\dd z
 =2^{-\frac{3}{2}}e^{-\frac{\ii|x|^2}{4\tau}}
 \overline{\wh v\left(t,\frac{x}{2}\right)}.
 \end{aligned}
\]
On differentiating in $\tau$, the derivative of the phase cancels
the linear term in the equation for $\overline{\wh v}$. Thus
\[
 g'(\tau,x)=-\frac{\ii}{2^{\frac32}\tau^2}
 e^{-\frac{\ii|x|^2}{4\tau}}
 \overline{\wh{F(v(t))}\left(\frac{x}{2}\right)}.
\]
Changing variables $x=2\xi$, $\dd t=-\tau^{-2}\dd\tau$ and using
\eqref{mass:small-data}, we obtain
\begin{equation}\label{pc:variation}
 \begin{aligned}
 &\||x|^{\frac12}g(\tau)\|_2^2
 =2\int_{\R^3}|\xi||\wh v(t,\xi)|^2\dd\xi
 =2\|v(t)\|_{\dot H^{\frac12}}^2\lesssim\delta^2,\qquad 0<\tau\le1,\\
 &\int_0^1\||x|^{\frac12}g'(\tau)\|_2\dd\tau
 =\sqrt2\int_0^\infty\|F(v(t))\|_{\dot H^{\frac12}}\dd t
 \lesssim\delta^3.
 \end{aligned}
\end{equation}
For $\mathcal R_h f(y):=hf(\sqrt h\,y)$, scaling gives
\begin{equation}\label{pc:profile}
 \begin{aligned}
 V_h(s)=\mathcal R_h V(hs)=S(s)\mathcal R_hg(hs),\qquad
 \||y|^{\frac{1}{2}}\mathcal R_h f\|_2
 =\||x|^{\frac{1}{2}}f\|_2.
 \end{aligned}
\end{equation}
By \eqref{pc:profile}, we have
\[
 V_h(s,y)=P_{\le\frac{1}{2}}V_h(s,y)
 +\sum_{N\ge1}S(s)P_N\mathcal R_hg(hs,y).
\]
For $a>0$, we set
$\chi_a(x):=1-\vartheta(\frac{4|x|}{a})$.
For $z$ in the support of $1-\chi_N$ we have $|z|\le N/2$.
Thus for $|y|\le N/4$ and $1\le s\le2$, the phase
$(y-z)\cdot\xi-s|\xi|^2$ has no stationary point on the support of
$P_N$. We therefore write $V_h=R_h+B_h$, where
\begin{equation}\label{pc:B}
 \begin{aligned}
 R_h(s,y)&=P_{\le\frac{1}{2}}V_h(s,y)
 +\sum_{N\ge1}S(s)P_N((1-\chi_N)\mathcal R_hg(hs,y)),\\
 B_h(s,y)&=\sum_{N\ge1}S(s)P_N(\chi_N\mathcal R_hg(hs,y)).
 \end{aligned}
\end{equation}
For fixed $h$, $\mathcal R_hg(hs)$ and its $s$-derivatives are
uniformly Schwartz on $[1,2]$. Since $\chi_N$ vanishes on $|y|\le N/4$,
the Schwartz seminorms of $\chi_N\mathcal R_hg(hs)$ and its
$s$-derivatives decay faster than any power of $N$. Thus the series for
$B_h$ converges in $C^\infty([1,2];\mathcal S)$.

Put $\mathcal P_h f=\sum_{N\ge1}P_N(\chi_N\mathcal R_h f)$.
For $a=N\sqrt h$, scaling gives
\[
 P_N(\chi_N\mathcal R_h f)=\mathcal R_h P_{\frac{N^2}{a}}(\chi_a f),
 \qquad \|\mathcal R_h f\|_2^2=\sqrt h\,\|f\|_2^2.
\]
For fixed $a$, $N$ determines $h=(a/N)^2$ and the frequencies
$N^2/a$ increase by a factor of four. Summing first in $N$ and
using Plancherel's theorem, we obtain
\begin{equation}\label{pc:double}
 \begin{aligned}
\sum_h \|\mathcal{P}_h f\|_{\dot H^{\frac{1}{2}}}^2 
 &\lesssim\sum_h\sum_{N\ge1}
 N\|P_N(\chi_N\mathcal R_h f)\|_2^2
 \le\sum_{a\in2^{\frac{1}{2}\Z}}a
 \sum_{N\ge1}\|P_{\frac{N^2}{a}}(\chi_a f)\|_2^2\\
 &\lesssim\sum_{a\in2^{\frac{1}{2}\Z}}a\|\chi_a f\|_2^2
 \le\int_{\R^3}
 \sum_{\substack{a\in2^{\frac{1}{2}\Z}\\a\le4|x|}}
 a|f(x)|^2\dd x
 \lesssim\||x|^{\frac{1}{2}}f\|_2^2.
 \end{aligned}
\end{equation}
By \eqref{pc:B},
\[
 B_h(s)=S(s)\mathcal P_hg(hs),\qquad
 (\ii\partial_s+\Delta)B_h(s)=\ii h S(s)\mathcal P_hg'(hs).
\]
Writing $g(hs)=g(1)-\int_{hs}^1g'(\tau)\dd\tau$ in the first identity
and changing variables $\tau=hs$ in the second, we obtain
\[
 \mathcal D_{\frac12}(B_h)
 \le\|\mathcal P_hg(1)\|_{\dot H^{\frac12}}
 +2\int_0^1\|\mathcal P_hg'(\tau)\|_{\dot H^{\frac12}}\dd\tau.
\]
Taking the $\ell^2$ norm in $h$ and applying Minkowski's inequality,
\eqref{pc:double} and \eqref{pc:variation}, we have
\begin{equation}\label{eq:Bh}
 \begin{aligned}
 \left(\sum_h\mathcal D_{\frac12}(B_h)^2\right)^{\frac12}
 &\le\left(\sum_h\|\mathcal P_hg(1)\|_{\dot H^{\frac12}}^2\right)^{\frac12}
 +2\int_0^1
 \left(\sum_h\|\mathcal{P}_h  g'(\tau)\|_{\dot H^{\frac{1}{2}}}^2
 \right)^{\frac{1}{2}}\dd\tau\\
 &\lesssim\||x|^{\frac{1}{2}}g(1)\|_2
 +\int_0^1\||x|^{\frac{1}{2}}g'(\tau)\|_2\dd\tau
 \lesssim\delta.
 \end{aligned}
\end{equation}

We next choose the common cutoff. Let $H_j=8j2^j$ for $j\ge1$.
Since $H_{j+1}\ge2H_j$, Plancherel's theorem gives
\[
\begin{aligned}
\sum_{j\ge1}\frac{\|P_{\le H_j}f\|_{\dot H^1}^2}{H_j}
\le\sum_{j\ge1}\int_{|\xi|\le2H_j}
\frac{|\xi|^2}{H_j}|\widehat f(\xi)|^2\dd\xi=\int_{\mathbb R^3}|\xi||\widehat f(\xi)|^2
\sum_{j:\,2H_j\ge|\xi|}
\frac{|\xi|}{H_j}\dd\xi\lesssim\|f\|_{\dot H^{\frac12}}^2.
\end{aligned}
\]
By Duhamel's formula, we have
\[
 \mathcal D_1(P_{\le H_j}B_h)
 \le\|P_{\le H_j}B_h(1)\|_{\dot H^1}
 +2\int_1^2
 \|P_{\le H_j}(\ii\partial_s+\Delta)B_h(s)\|_{\dot H^1}\dd s.
\]
Thus the preceding estimate and Minkowski's inequality give
\[
 \begin{aligned}
 \left(\sum_{j\ge1}
 \frac{\mathcal D_1(P_{\le H_j}B_h)^2}{H_j}\right)^{\frac{1}{2}}
 \lesssim\|B_h(1)\|_{\dot H^{\frac{1}{2}}}
 +\|(\ii\partial_s+\Delta)B_h\|_{L_s^1\dot H^{\frac{1}{2}}}\le\mathcal D_{\frac{1}{2}}(B_h).
 \end{aligned}
\]
Summing over $h$ and using \eqref{eq:Bh}, we obtain
\begin{equation}\label{pc:fullsum}
 \sum_{j\ge1}\frac{1}{H_j}\sum_h
 \mathcal D_1(P_{\le H_j}B_h)^2
 \lesssim\sum_h\mathcal D_{\frac{1}{2}}(B_h)^2
 \lesssim \delta^2.
\end{equation}
By averaging in \eqref{pc:fullsum}, we can choose an integer
$D_0\le D<2D_0$ such that
\[
 \frac{1}{H_D}\sum_h
 \mathcal D_1(P_{\le H_D}B_h)^2
 \lesssim\frac{\delta^2}{D_0}.
\]
Since $H_D=8D2^D$ and $D<2D_0$, we obtain
\[
 \sum_h\mathcal D_1(P_{\le H_D}B_h)^2
 \lesssim\frac{H_D}{D_0}\delta^2
 \lesssim2^D\delta^2.
\]
Since we summed over $h$ before averaging in $j$, the same $D$
works for all $h$. This proves \eqref{pc:cut}.

It remains to estimate $\nabla R_h$. For fixed $h$ and $1\le s\le2$, we set
$f_N=(1-\chi_N)\mathcal R_hg(hs)$.
By \eqref{pc:B}, Bernstein's inequality and \eqref{pc:nu}, we have
\[
 |\nabla R_h(s,y)|
 \le |\nabla P_{\le\frac12}V_h(s,y)|+\sum_{N\ge1}
 |\nabla[S(s)P_Nf_N](y)|\lesssim\delta+
\sum_{N\ge1}|\nabla[S(s)P_Nf_N](y)|.
\]
By \eqref{pc:profile} and \eqref{pc:variation}, we obtain
\[
 \supp f_N\subset\{|y|\le \frac{N}{2}\},\qquad
 \int_0^{\frac{N}{2}}\rho|U_{f_N}(\rho)|^2\dd\rho
 \lesssim\||y|^{\frac{1}{2}}f_N\|_2^2\lesssim\delta^2.
\]

Let $r=|y|>0$ and $G_N=S_1(s)P_NU_{f_N}$. By \eqref{rad:profile},
$r[S(s)P_Nf_N](r)=G_N(r)$. Let $K_N$ be the convolution kernel of
$S_1(s)P_N$ on the line. Since $U_{f_N}$ is odd, we have
\[
 G_N(u)=\int_0^{N/2}\big[K_N(u-\rho)-K_N(u+\rho)\big]
 U_{f_N}(\rho)\dd\rho.
\]
We use the cancellation in this difference for small $\rho$.

We first consider $1\le N\le4r$. By the dispersive estimate on the
line and Bernstein's inequality, $\|K_N^{(k)}\|_\infty\lesssim N^k$
for $k=1,2$, since $1\le s\le2$. Thus
\[
 |K_N'(u-\rho)-K_N'(u+\rho)|\lesssim N\min\{1,N\rho\}.
\]
By Cauchy--Schwarz and the weighted bound for $U_{f_N}$, we obtain
\[
 \|G_N'\|_\infty\lesssim
 \delta N\left(\int_0^{N/2}\min\{1,N\rho\}^2
 \frac{\dd\rho}{\rho}\right)^{\frac12}
 \lesssim\delta N\sqrt{\log(2+N)}.
\]
Since $G_N(0)=0$, we have
$|\partial_r(G_N(r)/r)|\le 2r^{-1}\|G_N'\|_\infty$.

\Needspace{9\baselineskip}
We next consider $N>4r$. Let $L_{N,s}$ be the convolution kernel of
$S(s)P_N$ on $\R^3$. For $z\in\supp f_N$ we have $|y-z|\le 3N/4$.
Changing variables $\xi=N\zeta$, we obtain
\[
 \nabla L_{N,s}(y-z)=\frac{N^4}{(2\pi)^3}\int_{\R^3}
 e^{\ii N^2(\frac{y-z}{N}\cdot\zeta-s|\zeta|^2)}
 \ii\zeta\big[\vartheta(|\zeta|)-\vartheta(2|\zeta|)\big]\dd\zeta.
\]
On the support of the integrand we have $\frac12\le|\zeta|\le2$.
Since $s\ge1$, it follows that
\[
 \left|\frac{y-z}{N}-2s\zeta\right|
 \ge 2s|\zeta|-\frac{|y-z|}{N}\ge\frac14.
\]
Integrating by parts three times in $\zeta$, we obtain
$|\nabla L_{N,s}(y-z)|\lesssim N^4(N^{-2})^3=N^{-2}$.
By Cauchy--Schwarz and the weighted bound for $f_N$, we have
\begin{equation}\label{pc:nonstat}
 |\nabla[S(s)P_Nf_N](y)|
 \lesssim N^{-2}\|f_N\|_1
 \le N^{-2}\||z|^{-\frac12}\|_{L^2(|z|\le N/2)}
 \||z|^{\frac12}f_N\|_2
 \lesssim\delta N^{-1}.
\end{equation}

Summing over dyadic $N$, we obtain
\[
 \begin{aligned}
 |\nabla R_h(s,y)|
 \lesssim\delta+
 \delta\sum_{\substack{N\ge1\\N>4r}}N^{-1}
 +\frac{\delta}{r}\sum_{1\le N\le4r}
 N\sqrt{\log(2+N)}\lesssim\delta\sqrt{\log(2+r)}
 \lesssim\delta\av y^{\frac{1}{3}}.
 \end{aligned}
\]
The estimate at $r=0$ follows by continuity.
\end{proof}

\section{A modified pseudoconformal energy}\label{work:section}

In this section, we prove Proposition~\ref{pc:goal}.
By \eqref{pc:transition}, $E_{\frac{h}{2}}(2)=2^{-\frac{3}{2}}E_h(1)$.
It suffices to control the increase of $E_h$ as $s$ goes from $2$
to $1$.

\begin{proposition}[Energy increment]\label{prop:increment}
There exist constants $0<c\le1$ and $C>0$ such that the following holds
for all sufficiently small $\delta>0$. Let $D$ be chosen as in
Lemma~\ref{pc:split}. Fix $h=2^{-n}$, $n\ge1$, and suppose that
\begin{equation}\label{pc:boot}
 \sigma=2^D\ge\Lambda_\varphi,\qquad 1\le s_0\le2,\qquad
 \sup_{s_0\le s\le2}E_h(s)\le c\sigma.
\end{equation}
Then we have
\begin{equation}\label{pc:change}
 \sup_{s_0\le s\le2}E_h(s)\le E_h(2)+C\delta\sigma.
\end{equation}
\end{proposition}

\begin{proof}[Proof of Proposition~\ref{pc:goal} assuming
Proposition~\ref{prop:increment}]
Fix $c$ and $C$ as in Proposition~\ref{prop:increment} and take
$\delta$ sufficiently small that $C\delta\le\frac{c}{4}$.
Let $D_0\ge4$ be the least integer such that
$2^{D_0}\ge\frac{2}{c}\Lambda_\varphi$, so we have \(2^{D_0}\lesssim\Lambda_\varphi\).  By Lemma~\ref{pc:split},
we choose $D_0\le D<2D_0$ independent of $h$ and set $\sigma=2^D$.

We prove by induction that $E_{2^{-n}}(2)\le\frac{c\sigma}{2}$ for every
$n\ge1$. For $n=1$,
\[
 E_{\frac{1}{2}}(2)\le\Lambda_\varphi
 \le\frac{c}{2}\,2^{D_0}
 \le\frac{c\sigma}{2}.
\]
Suppose $E_h(2)\le\frac{c\sigma}{2}$ for $h=2^{-n}$.
By continuity, \eqref{pc:boot} holds for some $1\le s_0<2$.
On any such interval $[s_0,2]$,
Proposition~\ref{prop:increment} gives
\[
 \sup_{s_0\le s\le2}E_h(s)
 \le E_h(2)+C\delta\sigma
 \le\frac{3}{4}c\sigma<c\sigma.
\]
Thus, by continuity and \eqref{pc:transition}, we obtain \(\sup_{1\le s\le2}E_h(s)
 \le\frac{3}{4}c\sigma\) and
\[
 \begin{aligned}
 E_{\frac{h}{2}}(2)
 =2^{-\frac{3}{2}}E_h(1)
 \le 2^{-\frac{3}{2}}\frac{3}{4}c\sigma
 \le\frac{c\sigma}{2}.
 \end{aligned}
\]
This completes the induction. Hence we have
 \[
 \sup_h\sup_{1\le s\le2}E_h(s)
 \le\frac{3}{4}c\sigma
 \le c\,2^{2D_0}\lesssim\Lambda_\varphi^2.\qedhere
\]
\end{proof}

\subsection{Rescaling and the modified energy identity}\label{sec:dilate}
The case $s_0=2$ in Proposition~\ref{prop:increment} is immediate.
Assume \eqref{pc:boot} for fixed $h$ and $s_0<2$.
We rescale $W_h$ by setting
\[
 w(t,x):=\sigma^{-1}W_h\left(s,\frac{x}{\sigma}\right),
 \qquad t=\sigma^2s\in I:=[\sigma^2s_0,2\sigma^2].
\]
Let $\lambda(t):=\frac{t}{\sigma^2}\in[1,2]$.
By \eqref{pc:energy} and \eqref{pc:boot}, we have
\[
 e(t):=\frac{1}{2}\|\nabla w(t)\|_2^2
 +\frac{\lambda(t)}{4}\|w(t)\|_4^4
 =\sigma^{-1}E_h(s)\le c.
\]
Thus, to prove \eqref{pc:change}, it suffices to show that
\[
 e(t)\le e(2\sigma^2)+C\delta,\qquad t\in I.
\]
Fix $\eta$ as in Proposition~\ref{prop:high} below. Then
we take $c$ sufficiently small so that
\[
 \|\nabla w\|_{L^\infty_tL^2_x(I)}
 +\|w\|_{L^\infty_tL^4_x(I)}
 \le (2c)^{\frac{1}{2}}+(4c)^{\frac{1}{4}}\le\eta.
\]
We also set \(v_*(t,x):=\sigma^{-1}V_h\left(s,\frac{x}{\sigma}\right)\).
By \eqref{pc:Weq}, we obtain
\begin{equation}\label{weq}
 \begin{aligned}
 (\ii\partial_t+\Delta)w
 =\lambda F(w)+g_1+g_2,\qquad
 (\ii\partial_t+\Delta)v_*=\lambda F(v_*),\\
 g_1=\lambda(2v_*|w|^2+\bar v_*w^2),\qquad
 g_2=\lambda(2|v_*|^2w+v_*^2\bar w).
 \end{aligned}
\end{equation}
\begin{subequations}\label{scaled}
By scaling and \eqref{pc:nu}, we have
\begin{equation}\label{scaled:v}
 \|v_*\|_{L^\infty_tL^3_x(I)}
 +\|v_*\|_{L^2_tL^\infty_x(I)}
 \lesssim\delta.
\end{equation}

We write $v_*=b+\rho$, where
\[
 b(t,x)=\sigma^{-1}B_h\left(s,\frac{x}{\sigma}\right),\qquad
 \rho(t,x)=\sigma^{-1}R_h\left(s,\frac{x}{\sigma}\right).
\]
By scaling and \eqref{pc:br}, we obtain
\begin{equation}\label{scaled:br}
 \mathcal D_{\frac12}(b;I)
 =\mathcal D_{\frac12}(B_h;[s_0,2])\lesssim\delta,\qquad
 |\nabla\rho(t,x)|
 \lesssim\delta\sigma^{-2}
 \av{\frac{x}{\sigma}}^{\frac13}.
\end{equation}

We set $a=P_{\le8D}b$. By scaling, \eqref{pc:cut} gives
\begin{equation}\label{scaled:a}
 \mathcal D_1(a;I)
 =\sigma^{-\frac12}
 \mathcal D_1(P_{\le8\sigma D}B_h;[s_0,2])
 \lesssim\delta.
\end{equation}
\end{subequations}

By \eqref{weq} and $(\ii w_t,w_t)=0$, we have
\[
 \begin{aligned}
 e'(t)
 =\frac{\lambda'}{4}\|w\|_4^4
   +(-\Delta w+\lambda F(w),w_t)=\frac{\lambda'}{4}\|w\|_4^4
   -(g_1,w_t)-(g_2,w_t).
 \end{aligned}
\]
To cancel $(g_1,w_t)$, note that $g_1=\lambda DF(w)v_*$, where
$DF(w)\zeta=2|w|^2\zeta+w^2\bar\zeta$ is self-adjoint for the real inner product.
By the product rule and \eqref{weq},
\[
 \begin{aligned}
 \frac{\dd}{\dd t}\big[\lambda(v_*,F(w))\big]
 &=\lambda'(v_*,F(w))
   +\lambda(\partial_t v_*,F(w))+\lambda(v_*,2|w|^2w_t+w^2\overline{w_t})\\
 &=\lambda'(v_*,F(w))
   +\lambda(\ii\Delta v_*,F(w))-\lambda^2(\ii F(v_*),F(w))+(g_1,w_t).
 \end{aligned}
\]
We split $v_*=a+(b-a)+\rho$. By \eqref{scaled:a} we control
$\nabla a$ in $L^\infty_tL^2_x$. This allows us to cancel
$\lambda(\ii\Delta a,F(w))$ by adding $(\nabla a,\nabla w)$
to the energy. Indeed, integration by parts and \eqref{weq} give
\[
 \begin{aligned}
 \frac{\dd}{\dd t}(\nabla a,\nabla w)
 &=-(a_t,\Delta w)-(\Delta a,w_t)=\big(\ii(\ii\partial_t+\Delta)a,\Delta w\big)
   -(\ii\Delta a,(\ii\partial_t+\Delta)w)\\
 &=\big(\ii(\ii\partial_t+\Delta)a,\Delta w\big)
   -\lambda(\ii\Delta a,F(w))
   -(\ii\Delta a,g_1+g_2).
 \end{aligned}
\]

We therefore define the modified energy
\[
 e_*(t):=e(t)+\lambda(v_*,F(w))+(\nabla a,\nabla w).
\]
Adding the three identities gives
\begin{equation}\label{pc:energyid}
 \begin{aligned}
 e_*'(t)
 &=\lambda'\left(\frac{1}{4}\|w\|_4^4+(v_*,F(w))\right)
   +\lambda(\ii\Delta(b-a),F(w))+\lambda(\ii\Delta \rho,F(w))\\
 &\quad-\lambda^2(\ii F(v_*),F(w))+\big(\ii(\ii\partial_t+\Delta)a,\Delta w\big)-(\ii\Delta a,g_1+g_2)-(g_2,w_t).
 \end{aligned}
\end{equation}
By \eqref{scaled:v}, \eqref{scaled:a},
H\"older's inequality and Sobolev embedding, we have
\[
 \begin{aligned}
 |e_*(t)-e(t)|
 &\lesssim\|v_*\|_3\|w\|_4^2\|w\|_6
   +\|\nabla a\|_2\|\nabla w\|_2
 \lesssim\delta.
 \end{aligned}
\]
It now suffices to prove $e_*(t)\le e_*(2\sigma^2)+C\delta$ for $t\in I$.

\subsection{Estimates for the energy increment}\label{sec:pair}
We set
\[
 Q(r)=\min\{r^{-\frac{1}{2}},r^{-\frac{2}{3}}\},\qquad
 \beta(r)=\av r^{-\frac{2}{3}},\qquad
 \|f\|_{L^2_rL^\infty_t}^2
 =\int_0^\infty\|f(\cdot,r)\|_{L^\infty_t(I)}^2\dd r.
\]
To estimate the term $\lambda(\ii\Delta(b-a),F(w))$ in
\eqref{pc:energyid}, we use the following decomposition
of $w$. We prove the proposition in Section~\ref{sec:high}.

\begin{proposition}[A nonlinear decomposition]\label{prop:high}
Let $D\ge4$ be an integer and $I$ a compact interval with
$0<|I|\le2^{2D}$. Suppose that
\[
 \begin{gathered}
 w,g_1,g_2\in C^\infty(I;\mathcal S_{\rm rad}(\R^3)),\qquad
 \lambda\in C^\infty(I;\R),\qquad |\lambda|\le2,\\
 (\ii\partial_t+\Delta)w=\lambda F(w)+g_1+g_2,\qquad
 \|\nabla w\|_{L^\infty_tL^2_x}+\|w\|_{L^\infty_tL^4_x}\le\eta.
 \end{gathered}
\]
If $\eta>0$ is sufficiently small, there exist
$p,z\in C(I;H^1_{\rm rad}(\R^3))$ with $w=p+z$.
With implicit constants independent of $D$ and $I$, we have
\begin{equation}\label{pair:p}
 \supp\wh p(t)\subset\{|\xi|\le D\},\qquad
 |p(t,r)|+|\nabla p(t,r)|\lesssim\eta\beta(r),
 \qquad t\in I,
\end{equation}
and for $z$ we have
\begin{equation}\label{split:w}
 \|z\|_{L^2_rL^\infty_t}+\|Q(|\nabla z|+|z|)\|_{\Ltwo}
 \lesssim\eta+\|Q^{-1}\nabla g_1\|_{\Ltwo}
 +\|\nabla g_2\|_{L^1_tL^2_x}.
\end{equation}
\end{proposition}

Since $|I|=\sigma^2(2-s_0)\le2^{2D}$, we apply
Proposition~\ref{prop:high} to \eqref{weq} and write $w=p+z$.
By \eqref{pair:p} and the definition of $b-a$, we have
\[
 \supp\wh{F(p)}\subset\{|\xi|\le3D\},\qquad
 \supp\wh{b-a}\subset\{|\xi|\ge8D\}.
\]
By Plancherel's theorem and integration by parts, we obtain
\begin{equation}\label{eq:orthogonal}
 \begin{aligned}
 (\ii\Delta(b-a),F(w))
 &=(\ii\Delta(b-a),F(w)-F(p))\\
 &=-(\ii\nabla(b-a),\nabla(F(w)-F(p))).
 \end{aligned}
\end{equation}
By \eqref{radbound}, \eqref{pair:p} and $\beta\le Q$, we have
$|w|+|p|+|\nabla p|\lesssim\eta Q$.
The product rule gives
\begin{equation}\label{eq:cubic-diff}
 \begin{aligned}
 |\nabla(F(w)-F(p))|
 \lesssim |w|^2|\nabla z|
 +(|w|+|p|)|z||\nabla p|\lesssim\eta(|w|+|p|)Q(r)(|\nabla z|+|z|).
 \end{aligned}
\end{equation}
We keep the factor $|w|+|p|$ for use with radial smoothing below.
Replacing it by $C\eta Q$ would give a logarithmic divergence
at the origin, since $Q\notin L^2(0,1)$.

We first estimate the terms containing $\nabla\rho$ in
$\nabla g_1$, $\nabla g_2$ and \eqref{pc:energyid}. Here we need a
bound for $\|W_h(s)\|_2$ under \eqref{pc:boot} alone, since the mass
sum in Section~\ref{sec:masssum} presupposes \eqref{pc:target}.
 
\begin{lemma}\label{lem:remainder}
Under the assumptions of Proposition~\ref{prop:increment},
we have
\begin{equation}\label{rho:products}
 \|w^2\nabla\rho\|_{L^1_tL^2_x}
 +\|Q^{-1}w^2\nabla\rho\|_{\Ltwo}\lesssim\delta,\qquad
 \|v_*w\nabla\rho\|_{L^1_tL^2_x}\lesssim\delta^2.
\end{equation}
\end{lemma}
\begin{proof}
We subtract the two conserved masses. By \eqref{eq:variable-change},
\[
 \begin{aligned}
 \|W_h(s)\|_2^2+2(V_h(s),W_h(s))
 &=h^{\frac12}\big(\|u(0)\|_2^2-\|v(0)\|_2^2\big)\\
 &=(2h)^{\frac12}\big[\|W_{\frac12}(2)\|_2^2
 +2(V_{\frac12}(2),W_{\frac12}(2))\big].
 \end{aligned}
\]
By \eqref{pc:variation}, \eqref{pc:profile}, the fractional
Hardy inequality, interpolation and Young's inequality, we obtain
\[
 \begin{aligned}
 |(V_h(s),W_h(s))|
 &=|(\mathcal R_hg(hs),S(-s)W_h)|\le\||x|^{\frac12}g(hs)\|_2
 \||y|^{-\frac12}S(-s)W_h\|_2\\
 &\le C\delta\|W_h\|_2^{\frac12}
 \|\nabla W_h\|_2^{\frac12}\le\frac14\|W_h\|_2^2
 +C\delta^{\frac43}E_h(s)^{\frac13}.
 \end{aligned}
\]
Applying this estimate at $(h,s)$ and $(\frac12,2)$ and using
$\|W_{\frac12}(2)\|_2^2=2^{-\frac12}\|\varphi\|_2^2$, we obtain
from \eqref{pc:boot} and the definition of $\Lambda_\varphi$
\[
 \begin{aligned}
 \|W_h(s)\|_2^2
 \lesssim h^{\frac12}
 \big(\|\varphi\|_2^2
 +\delta^{\frac43}E_{\frac12}(2)^{\frac13}\big)
 +\delta^{\frac43}E_h(s)^{\frac13}\lesssim h^{\frac12}\Lambda_\varphi^{\frac13}
 +\delta^{\frac43}\sigma^{\frac13}
 \lesssim\sigma^{\frac13}.
 \end{aligned}
\]

By scaling, \eqref{rad:profile} and the one-dimensional inequality
$\|U_w\|_\infty^2\le2\|U_w\|_2\|\partial_rU_w\|_2$, we have
\[
 \begin{aligned}
 \|w(t)\|_2^2
 =\sigma\|W_h(s)\|_2^2\lesssim\sigma^{\frac43},\qquad
 \|rw\|_\infty^2
 \lesssim\|w\|_2\|\nabla w\|_2
 \lesssim\sigma^{\frac23}.
 \end{aligned}
\]
The sixth power of $\|\varphi\|_2$ in $\Lambda_\varphi$ allows us
to bound $\sigma^{-1}\|rw\|_\infty\|w\|_2$ uniformly. Writing
$\omega(x)=\av{x/\sigma}$, we have
\[
 \begin{aligned}
 \|\omega w^2\|_2
 &\le\|w\|_4^2+\sigma^{-1}\|rw\|_\infty\|w\|_2
 \lesssim\eta^2+\sigma^{-1}\sigma^{\frac13}\sigma^{\frac23}\lesssim1,\\
 \|\omega^{\frac13}w\|_6^3
 &=\|\omega w^3\|_2\le\|w\|_6^3
 +\sigma^{-1}\|rw\|_\infty\|w\|_4^2\lesssim1.
 \end{aligned}
\]
Since $Q^{-1}\le\sigma^{\frac23}\omega^{\frac23}$ and $|I|\le\sigma^2$,
\eqref{scaled:v} and \eqref{scaled:br} give
\[
 \begin{aligned}
 \|w^2\nabla\rho\|_{L_t^1L_x^2}
 &\lesssim\delta\sigma^{-2}|I|
 \|\omega w^2\|_{L^\infty_tL^2_x}\lesssim\delta,\\
 \|Q^{-1}w^2\nabla\rho\|_{\Ltwo}
 &\lesssim\delta\sigma^{-\frac43}|I|^{\frac12}
 \|\omega w^2\|_{L^\infty_tL^2_x}\lesssim\delta\sigma^{-\frac13},\\
 \|v_*w\nabla\rho\|_{L_t^1L_x^2}
 &\lesssim\delta\sigma^{-2}|I|
 \|v_*\|_{L^\infty_tL^3_x}
 \|\omega^{\frac13}w\|_{L^\infty_tL^6_x}\lesssim\delta^2.
 \end{aligned}
\]
This proves \eqref{rho:products}.
\end{proof}

We now estimate the mixed terms in \eqref{weq}
and the high frequency term in \eqref{pc:energyid}.

\begin{lemma}\label{lem:pair}
Suppose that \eqref{pc:boot} holds with $D$ and $\delta$ as in
Proposition~\ref{prop:increment}. Then we have
\begin{align}
 \|w\nabla a\|_{\Ltwo}+\|w\nabla b\|_{\Ltwo}
 +\|v_*\nabla w\|_{\Ltwo}
 &\lesssim\delta\eta,\qquad
 \|\nabla g_2\|_{L^1_tL^2_x}\lesssim\delta^2,\label{pc:mixed}\\
 \int_I|(\ii\Delta(b-a),F(w))|\dd t
 &\lesssim\delta.\label{pc:linear}
\end{align}
\end{lemma}

\begin{proof}
Since $a=P_{\le8D}b$, Duhamel's formula and
\eqref{rad:smoothing} give
\[
 \|r\partial_r b\|_{L^\infty_rL^2_t}
 +\|r\partial_r a\|_{L^\infty_rL^2_t}
 \lesssim\mathcal D_{\frac12}(b;I).
\]
For radial $f$, H\"older's inequality and \eqref{scaled:br}
give
\begin{equation}\label{eq:freeproduct}
 \begin{aligned}
 \|f\nabla b\|_{\Ltwo}+\|f\nabla a\|_{\Ltwo}
 \lesssim\|f\|_{L^2_rL^\infty_t}
 \big(\|r\partial_r b\|_{L^\infty_rL^2_t}
 +\|r\partial_r a\|_{L^\infty_rL^2_t}\big)\lesssim\delta\|f\|_{L^2_rL^\infty_t}.
 \end{aligned}
\end{equation}
Taking $f=w$ in \eqref{eq:freeproduct} and using
\eqref{scaled:v}, we obtain
\begin{equation}\label{x:mixed}
 \begin{aligned}
 \|w\nabla b\|_{\Ltwo}
 +\|w\nabla a\|_{\Ltwo}
 +\|v_*\nabla w\|_{\Ltwo}
 &\lesssim\delta\|w\|_{L^2_rL^\infty_t}
 +\|v_*\|_{L^2_tL^\infty_x}
 \|\nabla w\|_{L^\infty_tL^2_x}\\
 &\lesssim\delta\big(\eta+\|w\|_{L^2_rL^\infty_t}\big).
 \end{aligned}
\end{equation}
Since $v_*=b+\rho$ and $|w|\lesssim\eta Q$,
by the product rule, \eqref{weq}, \eqref{rho:products}
and \eqref{x:mixed}, we obtain
\[
 \begin{aligned}
 \|Q^{-1}\nabla g_1\|_{\Ltwo}
 &\lesssim\|Q^{-1}w^2\nabla b\|_{\Ltwo}
 +\|Q^{-1}wv_*\nabla w\|_{\Ltwo}
 +\|Q^{-1}w^2\nabla\rho\|_{\Ltwo}\\
 &\lesssim\eta\big(\|w\nabla b\|_{\Ltwo}
 +\|v_*\nabla w\|_{\Ltwo}\big)+\delta\lesssim\delta+\delta\eta\|w\|_{L^2_rL^\infty_t}.
 \end{aligned}
\]
Similarly, by H\"older's inequality, \eqref{scaled:v},
\eqref{rho:products} and \eqref{x:mixed}, we have
\[
 \begin{aligned}
 \|\nabla g_2\|_{L^1_tL^2_x}
 &\lesssim\|v_*w\nabla b\|_{L^1_tL^2_x}
 +\|v_*^2\nabla w\|_{L^1_tL^2_x}
 +\|v_*w\nabla\rho\|_{L^1_tL^2_x}\\
 &\lesssim\delta\big(\|w\nabla b\|_{\Ltwo}
 +\|v_*\nabla w\|_{\Ltwo}\big)+\delta^2\lesssim\delta^2\big(1+\|w\|_{L^2_rL^\infty_t}\big).
 \end{aligned}
\]
By \eqref{pair:p} and $\beta\in L^2(0,\infty)$, we have
$\|p\|_{L^2_rL^\infty_t}\lesssim\eta$.
Since $w=p+z$, \eqref{split:w} and the above estimates give
\[
 \begin{aligned}
 \|w\|_{L^2_rL^\infty_t}
 +\|Q(|\nabla z|+|z|)\|_{\Ltwo}
 \le C(\eta+\delta+\delta^2)
 +C\delta(\eta+\delta)\|w\|_{L^2_rL^\infty_t}.
 \end{aligned}
\]
Since $w\in C(I;\mathcal S(\R^3))$, the norm
$\|w\|_{L^2_rL^\infty_t}$ is finite. Taking $\delta\le\eta$ with
$C\delta(\eta+\delta)\le\frac12$, we absorb the last term and obtain
\begin{equation}\label{eq:w-Q-estimate}
 \|w\|_{L^2_rL^\infty_t}
 +\|Q(|\nabla z|+|z|)\|_{\Ltwo}\lesssim\eta.
\end{equation}
Thus \eqref{x:mixed} and the estimate for $\nabla g_2$
give \eqref{pc:mixed}.

We now prove \eqref{pc:linear}.
By \eqref{eq:orthogonal}, \eqref{eq:cubic-diff}, 
H\"older's inequality, \eqref{eq:freeproduct} and \eqref{eq:w-Q-estimate},
we obtain
\begin{equation}\label{eq:pairbound}
 \begin{aligned}
 \int_I|(\ii\nabla(b-a),
 \nabla(F(w)-F(p)))|\dd t
 &\lesssim\eta\|(|w|+|p|)\nabla(b-a)\|_{\Ltwo}
 \|Q(|\nabla z|+|z|)\|_{\Ltwo}\\
 &\lesssim\delta\eta
 \big(\|w\|_{L^2_rL^\infty_t}
 +\|p\|_{L^2_rL^\infty_t}\big)
 \|Q(|\nabla z|+|z|)\|_{\Ltwo}\\
 &\lesssim\delta\eta^3\lesssim\delta.
 \end{aligned}
\end{equation}
This proves \eqref{pc:linear}.
\end{proof}

\begin{proof}[Proof of Proposition~\ref{prop:increment}]
Since $\lambda'|I|\le1$, H\"older's inequality, Sobolev
embedding and \eqref{scaled:v} give
\[
 \begin{aligned}
 \int_I\lambda'|(v_*,F(w))|\dd t
 &\le\sigma^{-2}|I|
 \sup_{t\in I}\big(\|v_*\|_3\|w\|_4^2\|w\|_6\big)
 \lesssim\delta.
 \end{aligned}
\]
Integrating by parts and using \eqref{rho:products},
\eqref{scaled:a} and \eqref{pc:mixed}, we obtain
\[
 \begin{aligned}
 \int_I|\lambda(\ii\Delta\rho,F(w))|\dd t
 &\lesssim\|w^2\nabla\rho\|_{L^1_tL^2_x}
 \|\nabla w\|_{L^\infty_tL^2_x}\lesssim\delta,\\
 \int_I\Big(
 \big|\big(\ii(\ii\partial_t+\Delta)a,\Delta w\big)\big|
 +|(\ii\Delta a,g_2)|\Big)\dd t
 &\lesssim\mathcal D_1(a;I)
 \big(\|\nabla w\|_{L^\infty_tL^2_x}
 +\|\nabla g_2\|_{L^1_tL^2_x}\big)
 \lesssim\delta.
 \end{aligned}
\]
By the product rule, integration by parts, \eqref{scaled:a},
\eqref{rho:products} and \eqref{pc:mixed}, we obtain
\[
 \begin{aligned}
 \int_I|(\ii\Delta a,g_1)|\dd t
 \lesssim\|w\nabla a\|_{\Ltwo}
 \big(\|w\nabla b\|_{\Ltwo}
 +\|v_*\nabla w\|_{\Ltwo}\big)+\|\nabla a\|_{L^\infty_tL^2_x}
 \|w^2\nabla\rho\|_{L^1_tL^2_x}
 \lesssim\delta^2.
 \end{aligned}
\]
By \eqref{weq} and $(g_2,\ii g_2)=0$, integration by parts
gives
\[
 -(g_2,w_t)
 =(\nabla g_2,\ii\nabla w)
 +(g_2,\ii\lambda F(w)+\ii g_1).
\]
Thus H\"older's inequality, \eqref{scaled:v}
and \eqref{pc:mixed} give
\[
 \begin{aligned}
 &\int_I\big(\lambda^2|(\ii F(v_*),F(w))|
 +|(g_2,w_t)|\big)\dd t\\
 &\qquad\lesssim\|\nabla g_2\|_{L^1_tL^2_x}
 \|\nabla w\|_{L^\infty_tL^2_x}
 +\int_I\int_{\R^3}
 \big(|v_*|^2|w|^4+|v_*|^3|w|^3\big)\dd x\dd t\\
 &\qquad\lesssim\delta^2
 +\|v_*\|_{L^2_tL^\infty_x}^2
 \sup_{t\in I}\big(\|w\|_4^4
 +\|v_*\|_3\|w\|_4^2\|w\|_6\big)
 \lesssim\delta^2.
 \end{aligned}
\]
Integrating \eqref{pc:energyid} from $t$ to $2\sigma^2$, we may
drop the contribution of $\frac{\lambda'}4\|w\|_4^4$ in the upper
bound for $e_*(t)$, since $\lambda'>0$. By \eqref{pc:linear} and
the above estimates,
\[
 e_*(t)\le e_*(2\sigma^2)+C\delta,\qquad t\in I.
\]
Since $|e-e_*|\lesssim\delta$ and $E_h(s)=\sigma e(t)$,
this gives \eqref{pc:change}.
\end{proof}

\Needspace{12\baselineskip}
\section{A nonlinear decomposition on long intervals}\label{sec:high}
In this section, we prove Proposition~\ref{prop:high}.
We first estimate the waves traveling toward the origin from the
two endpoints of $I$. We then choose $p$ so that in the expansion
of $r(w-p)$ the Duhamel terms on the bands $1\le j<D$ involve
$F(w)-F(p)$. For $j\ge D$ we use the decay in $j$ of the contribution
of $F(p)$. This is the only step where we use the
bound $|I|\le2^{2D}$ (see Lemma~\ref{lem:approx}).

\subsection{Forward and backward propagation}\label{sec:bands}
Let $I=[t_0,t_1]$. We extend radial functions evenly to the line,
so that $U_f(t,r)=rf(t,r)$ is odd.
By \eqref{rad:profile} and the equation in Proposition~\ref{prop:high},
we have
\[
 (\ii\partial_t+\partial_r^2)U_w=H,\qquad
 H=r\{\lambda F(w)+g_1+g_2\}.
\]
We choose an even function
$\phi\in C_c^\infty((-\frac34,\frac34))$ such that \(\phi\ge0\) and \(\sum_{j\in\Z}\phi(\xi-j)=1\).
We set
\[
 \pi_0(\xi)=\phi(\xi),\qquad
 \pi_j(\xi)=\phi(\xi-j)+\phi(\xi+j)\quad(j\ge1).
\]
We use the same notation for the corresponding Fourier multipliers
on the line. Setting $U_{w,j}=\pi_jU_w$, we have $U_w=\sum_{j\ge0}U_{w,j}$,
$\supp\wh{U_{w,j}}\subset\{\xi:\big||\xi|-j\big|\le\frac34\}$ and
\[
(\ii\partial_t+\partial_r^2)U_{w,j}=\pi_jH.
\]

Let $\chi\in C_c^\infty((-\frac78,\frac78))$ be even
with $\chi=1$ on $[-\frac34,\frac34]$.
For $j\ge1$, we set $P_j^\pm(\xi)=\chi(\xi\mp j)$.
Then we have
\[
 U_{w,j}=P_j^-U_{w,j}+P_j^+U_{w,j}.
\]
As in \cite{TaoWeak} (see also \cite{KVZ,BDSW}),
we apply Duhamel's formula forward from $t_0$
for $P_j^-$ and backward from $t_1$ for $P_j^+$ to obtain
\[
 \begin{aligned}
 U_{w,j}(t)
 &=S_1(t-t_0)P_j^-U_{w,j}(t_0)
 +S_1(t-t_1)P_j^+U_{w,j}(t_1)\\
 &\quad+\ii\int_t^{t_1}S_1(t-s)P_j^+\pi_jH(s)\dd s
 -\ii\int_{t_0}^tS_1(t-s)P_j^-\pi_jH(s)\dd s.
 \end{aligned}
\]

We shall estimate each term on $r>0$. To recover an odd function
with Fourier support in a slightly larger band, we extend the
restriction to $r>0$ by oddness and localize once more. Set
\[
 \Pi_j f=(P_j^-+P_j^+)
 \big[\one_{\{r>0\}}f(r)-\one_{\{r<0\}}f(-r)\big].
\]
For general $H\in L^1_tL^2_r(I\times\R)$, we set
\[
 \begin{aligned}
 L_j(t)&=\Pi_j\big[
 S_1(t-t_0)P_j^-U_{w,j}(t_0)
 +S_1(t-t_1)P_j^+U_{w,j}(t_1)\big],\\
 T_jH(t)&=\ii\Pi_j\left[
 \int_t^{t_1}S_1(t-s)P_j^+\pi_jH(s)\dd s
 -\int_{t_0}^tS_1(t-s)P_j^-\pi_jH(s)\dd s
 \right].
 \end{aligned}
\]
Since $U_{w,j}$ is odd and $P_j^-+P_j^+$ equals one on its Fourier
support, $\Pi_jU_{w,j}=U_{w,j}$. Applying $\Pi_j$ to the Duhamel formula gives
\begin{equation}\label{band:eq}
 U_{w,j}=L_j+T_j\big(r\{\lambda F(w)+g_1+g_2\}\big).
\end{equation}
For $f=L_j,T_jH$, we have
\[
 f(t,-r)=-f(t,r),\qquad
 \supp\wh f\subset
 \big\{\xi:\big||\xi|-j\big|\le\tfrac78\big\}.
\]
To estimate $L_j$ and $T_jH$, we set
\( X_j(f)=\|f\|_{L^\infty_tL^2_r}
 +\sqrt j\,\|\beta f\|_{L^2_{t,r}}\).

\begin{lemma}\label{propag}
Let $j\ge1$ and $H\in L^1_tL^2_r(I\times\R)$ with $H(t,-r)=-H(t,r)$.
Then, uniformly in $I$ and $j$, we have
\begin{align}
 &X_j(L_j)
 \lesssim\|U_{w,j}(t_0)\|_2+\|U_{w,j}(t_1)\|_2,
 \label{band:free}\\
 &X_j(T_jH)
 \lesssim\min\big\{
 \|\pi_jH\|_{L^1_tL^2_r},
 j^{-\frac{1}{2}}\|\beta^{-1}\pi_jH\|_{L^2_{t,r}}
 \big\},
 \label{band:two}\\
 &j\|T_jH\|_{L^\infty_tL^2_r}
 \lesssim\|\beta^{-2}\pi_jH\|_{L^\infty_tL^2_r}.
 \label{band:inf}
\end{align}
\end{lemma}
\begin{proof}
The kernels of $P_j^\pm$ are bounded by $C\av r^{-3}$, uniformly
in $j$, by three integrations by parts. Thus
\[
 |\Pi_j f(r)|\lesssim\int_\R\av{r-y}^{-3}|f(|y|)|\dd y.
\]
Since $\beta(r)/\beta(y)\lesssim\av{r-y}^{\frac23}$, multiplying
by $\beta(r)$ leaves the integrable kernel $\av{r-y}^{-\frac73}$
acting on $\beta(y)|f(|y|)|$. Young's inequality gives
\begin{equation}\label{eq:Pi-j-estimate}
 \begin{aligned}
 \|\Pi_j f\|_2
 &\lesssim\|\av r^{-3}\|_{L^1_r}
 \|f(|r|)\|_{L^2_r}
 \lesssim\|\one_{\{r>0\}}f\|_2,\\
 \|\beta\Pi_j f\|_2
 &\lesssim\|\av r^{-\frac73}\|_{L^1_r}
 \|\beta(r)f(|r|)\|_{L^2_r}
 \lesssim\|\one_{\{r>0\}}\beta f\|_2.
 \end{aligned}
\end{equation}
By Plancherel's theorem, \eqref{line:smoothing}
and H\"older's inequality, we obtain
\begin{equation}\label{eq:band:free-proof}
    \begin{aligned}
     X_j(S_1(t)P_j^\pm f)
 &\lesssim \|P_j^\pm f\|_2 +\sqrt j\|\beta\|_{L^2_r}
\|S_1(t)P_j^\pm f\|_{L^\infty_rL^2_t}\\
&\lesssim\|P_j^\pm f\|_2
 +\sqrt j\,\|P_j^\pm f\|_{\dot H^{-\frac12}(\R)}
 \lesssim\|f\|_2.
\end{aligned}
\end{equation}
By \eqref{eq:Pi-j-estimate} and \eqref{eq:band:free-proof},
the triangle inequality gives \eqref{band:free}.
By Minkowski's inequality, we also obtain
\[
 X_j(T_jH)\lesssim\|\pi_jH\|_{L^1_tL^2_r}.
\]

For the remaining estimates we put $h=\pi_jH$ and write
\[
 T_jH(t)=\int_I K_j(t-s)h(s)\dd s,\qquad
 K_j(\tau)=\ii\Pi_j S_1(\tau)
 \big(\one_{\{\tau<0\}}P_j^+-\one_{\{\tau>0\}}P_j^-\big).
\]
The group velocity on either band has magnitude comparable to $j$.
We therefore split the integral according to the size of $j|t-s|$. Set
\[
 E_1=\{\tau:j|\tau|<2\},\qquad
 E_A=\{\tau:A\le j|\tau|<2A\}\quad(A=2,4,8,\ldots).
\]
We claim that for dyadic $A\ge1$ and $b=1,2$,
\begin{equation}\label{eq:band-window}
 \sup_{\tau\in E_A}\|K_j(\tau)f\|_2
 +\sqrt j\left(\int_{E_A}\|\beta K_j(\tau)f\|_2^2\dd\tau\right)^{\frac12}
 \lesssim A^{-\frac{2b}{3}}\|\beta^{-b}f\|_2.
\end{equation}
For $A=1$ this follows from \eqref{eq:Pi-j-estimate} and
\eqref{eq:band:free-proof}. For $A\ge2$ we split $f$ at $|y|=A/8$.
The same estimates apply to the part supported in $|y|\ge A/8$,
since there $\beta(y)^b\lesssim A^{-\frac{2b}{3}}$.

It remains to consider $f$ supported in $|y|\le A/8$.
For $\tau\in E_A$ with $\pm\tau<0$ and $|\xi\mp j|\le\frac78$,
we have $\tau\xi<0$ and $|\xi|\ge j-\tfrac78\ge j/8$.
Thus for $r>0$,
\[
 r-y-2\tau\xi\ge r-\frac A8+\frac{j|\tau|}{4}\ge r+\frac A8.
\]
Since $|\tau|\le2A/j$, for $0\le k\le3$ we have
\[
 \left|\partial_\xi^k\frac{1}{r-y-2\tau\xi}\right|
 \lesssim\frac{|\tau|^k}{(r+A)^{k+1}}\lesssim(r+A)^{-1}.
\]
By the choice of $\chi$ and integration by parts three times in $\xi$,
we obtain
\[
 \left|\int_\R e^{\ii((r-y)\xi-\tau\xi^2)}
 \chi(\xi\mp j)\dd\xi\right|\lesssim(r+A)^{-3}.
\]
By \eqref{eq:Pi-j-estimate}, Fourier inversion and the Cauchy--Schwarz
inequality, we have
\[
 \|K_j(\tau)f\|_2\lesssim
 \left(\int_0^\infty(r+A)^{-6}\dd r\right)^{\frac12}\|f\|_1
 \lesssim A^{-2}\|f\|_2.
\]
Since $|E_A|\lesssim A/j$ and $\beta\le1$, the left hand side of
\eqref{eq:band-window} is bounded by
\[
 C(1+\sqrt{j|E_A|})A^{-2}\|f\|_2
 \lesssim A^{-\frac32}\|f\|_2.
\]
This proves \eqref{eq:band-window} for both values of $b$.

We write $T_jH=\sum_A V_A$, where
\[
 V_A(t)=\int_{\{s\in I:t-s\in E_A\}}K_j(t-s)h(s)\dd s.
\]
The sum is finite since $j|t-s|\le j|I|$.
For fixed $t$ the integration is over a set of measure at most $|E_A|$.
By Cauchy--Schwarz in $s$ and Fubini's theorem, we obtain
\[
 \begin{aligned}
 \|V_A(t)\|_2^2
 &\le |E_A|\int_I\sup_{\tau\in E_A}\|K_j(\tau)h(s)\|_2^2\dd s,\\
 \|\beta V_A\|_{L^2_{t,r}}^2
 &\le |E_A|\int_I\int_{E_A}\|\beta K_j(\tau)h(s)\|_2^2\dd\tau\dd s.
 \end{aligned}
\]
Hence \eqref{eq:band-window} with $b=1$ gives
\begin{equation}\label{eq:band-window-source}
 X_j(V_A)\lesssim\left(\frac Aj\right)^{\frac12}
 A^{-\frac23}\|\beta^{-1}h\|_{L^2_{t,r}}
 =j^{-\frac12}A^{-\frac16}\|\beta^{-1}h\|_{L^2_{t,r}}.
\end{equation}
Summing \eqref{eq:band-window-source} over dyadic $A\ge1$ gives the second bound in \eqref{band:two}.

Since $\av{j\tau}$ is comparable to $A$ on $E_A$, the first term
in \eqref{eq:band-window} with $b=2$ gives
\[
 \|T_jH(t)\|_2
 \lesssim\int_I\frac{\|\beta^{-2}\pi_jH(s)\|_2}
 {\av{j(t-s)}^{\frac43}}\dd s
 \lesssim\frac1j\|\beta^{-2}\pi_jH\|_{L^\infty_tL^2_r}.
\]
This proves \eqref{band:inf}.
\end{proof}

\subsection{An equation for the low frequencies}\label{sec:cubic}
Let $p_0=r^{-1}U_{w,0}$. By \eqref{rad:profile},
$p_0=\pi_0(|\nabla|)w$. Hence Young's inequality gives
\[
 \|\nabla p_0(t)\|_2+\|p_0(t)\|_4
 \lesssim\|\nabla w(t)\|_2+\|w(t)\|_4\le\eta.
\]
Bernstein's inequality and \eqref{radbound} give
\begin{equation}\label{zero:band}
 |p_0(t,r)|\lesssim\eta(1+|r|^{\frac23})^{-1}
 \lesssim\eta\beta(r).
\end{equation}

For $H$ as in Lemma~\ref{propag}, \eqref{band:two} gives
\[
 jX_j(T_jH)
 \lesssim\sqrt j\,\|\beta^{-1}\pi_jH\|_{L^2_{t,r}}
 \le\sqrt{j|I|}\,\|\beta^{-2}\pi_jH\|_{L^\infty_tL^2_r}.
\]
To avoid the loss $|I|^{\frac12}$ for $1\le j<D$,
we use \eqref{band:inf} to solve
\begin{equation}\label{auxeq}
 U_p=rp=U_{w,0}
 +\sum_{1\le j<D}T_j(\lambda rF(p)).
\end{equation}
For $1\le j<D$, subtracting $T_j(\lambda rF(p))$ from
\eqref{band:eq} replaces $F(w)$ by $F(w)-F(p)$ in the Duhamel
integral. For $j\ge D$ we shall use the weight $2^j$ to compensate
for the factor $|I|^{\frac12}$.

\begin{lemma}\label{lem:approx}
For $\eta>0$ sufficiently small, there exists a solution
$p\in C(I;H^1_{\rm rad}(\R^3))$ of \eqref{auxeq} with
$\supp\wh p(t)\subset\{|\xi|\le D-\tfrac18\}$. Moreover, we have
\begin{gather}
 \sum_{1\le j<D}j2^j\|T_j(\lambda rF(p))\|_{L^\infty_tL^2_r}
 +\|\beta^{-1}(|p|+|\nabla p|)\|_{L^\infty_{t,r}}
 \lesssim\eta,\label{auxest}\\*
 \sum_{j\ge D}jX_j(T_j(\lambda rF(p)))
 \lesssim\eta^3.\label{auxtail}
\end{gather}
\end{lemma}

\begin{proof}
Let $A_0=U_{w,0}$. We set
\[
 B_\eta=\left\{
 (A_j)_{1\le j<D}:
 \begin{gathered}
 A_j\in C(I;L^2(\R)),\qquad
 A_j(t,-r)=-A_j(t,r),\\
 \supp\wh A_j(t)\subset
 \big\{\xi:\big||\xi|-j\big|\le\tfrac78\big\},\qquad
 \|A\|_B\le\eta
 \end{gathered}
 \right\},
\]
where
\[
 \|A\|_B=
 \sum_{1\le j<D}j2^j\|A_j\|_{L^\infty_tL^2_r}.
\]
Since $B_\eta$ is a closed subset of the finite product
of $C(I;L^2(\R))$, it is complete with respect to
the metric induced by $\|\cdot\|_B$.
For $A\in B_\eta$, we set
\[
 p_k=r^{-1}A_k\quad(0\le k<D),\qquad
 p=\sum_{k=0}^{D-1}p_k,
\]
and define $\Phi_j(A)=T_j(\lambda rF(p))$
for $1\le j<D$.
By \eqref{rad:profile} and Sobolev embedding,
we have $p\in C(I;H^1_{\rm rad}(\R^3))$ and
\[
 \begin{gathered}
 \supp\wh p(t)\subset\{|\xi|\le D-\tfrac18\},\\
 \|\lambda rF(p)\|_{L^1_tL^2_r}
 \lesssim |I|\|\nabla p\|_{L^\infty_tL^2_x}^3<\infty.
 \end{gathered}
\]
By the definition of $T_j$, we have
\[
 \begin{gathered}
 \Phi_j(A)\in C(I;L^2(\R)),\qquad
 \Phi_j(A)(t,-r)=-\Phi_j(A)(t,r),\\
 \supp\wh{\Phi_j(A)}(t)
 \subset\big\{\xi:\big||\xi|-j\big|\le\tfrac78\big\}.
 \end{gathered}
\]
We estimate the source on all bands, including those needed
in \eqref{auxtail}. By \eqref{band:inf},
\begin{equation}\label{eq:B-B}
 \begin{aligned}
 \|\Phi(A)\|_B
 &=\sum_{1\le j<D}j2^j
 \|T_j(\lambda rF(p))\|_{L^\infty_tL^2_r}\lesssim\sum_{1\le j<D}2^j
 \|\beta^{-2}\pi_j(\lambda rF(p))\|_{L^\infty_tL^2_r}\\
 &\le\sum_{j\ge1}j2^j
 \|\beta^{-2}\pi_j(\lambda rF(p))\|_{L^\infty_tL^2_r}.
 \end{aligned}
\end{equation}
Let $c_0=\eta$ and $c_k=k\|A_k\|_{L^\infty_tL^2_r}$
for $1\le k<D$.
For $k=0$ we estimate $\partial_r A_0$ directly, since $\|A_0\|_2$
need not be small. By \eqref{rad:profile} and Plancherel's theorem,
\[
 \|r\partial_rp_k\|_{L^\infty_tL^2_r}
 =\|\partial_rA_k\|_{L^\infty_tL^2_r}
 \lesssim c_k,\qquad 0\le k<D.
\]
Indeed, for $k=0$ we use $\|\nabla p_0\|_{L^\infty_tL^2_x}\lesssim\eta$,
and for $k\ge1$ we use the Fourier support of $A_k$.
The bands have uniformly bounded width. Hence for $b=1,2$,
Cauchy--Schwarz gives
\[
 \begin{aligned}
 \|\partial_r^bA_k\|_{L^\infty_{t,r}}
 \lesssim
 \||\xi|^b\wh A_k\|_{L^\infty_tL^1_\xi}\lesssim(1+k)^{b-1}
 \|\partial_rA_k\|_{L^\infty_tL^2_r}
 \lesssim(1+k)^{b-1}c_k.
 \end{aligned}
\]
Since $A_k(t,0)=0$, we obtain
\[
\begin{aligned}
    |p_k(t,r)|+(1+k)^{-1}|\partial_rp_k(t,r)|&\le\int_0^1
|\partial_rA_k(t,\theta r)|\dd\theta+(1+k)^{-1}\int_0^1\theta
|\partial_r^2A_k(t,\theta r)|\dd\theta\\
&\lesssim \|\partial_rA_k\|_{L^\infty_{t,r}}+(1+k)^{-1}\|\partial_r^2A_k\|_{L^\infty_{t,r}}\lesssim c_k.
\end{aligned}
\]
For $|r|\ge1$, by \eqref{zero:band}, we have $|p_0(t,r)|\lesssim c_0\beta(r)$.
For $1\le k<D$ and $|r|\ge1$, Bernstein's inequality gives
\[
 |p_k(t,r)|
 =|r|^{-1}|A_k(t,r)|
 \lesssim |r|^{-1}\|A_k(t)\|_2
 \lesssim c_k\beta(r).
\]
Since $r\partial_rp_k=\partial_rA_k-p_k$,
for $0\le k<D$ and $|r|\ge1$, we obtain
\[
 \begin{aligned}
 |\partial_rp_k(t,r)|
 \le |r|^{-1}
 \big(|\partial_rA_k(t,r)|+|p_k(t,r)|\big)\lesssim |r|^{-1}c_k
 \lesssim c_k\beta(r).
 \end{aligned}
\]
Combining these estimates, we obtain
\begin{equation}\label{auxband}
 |p_k|+(1+k)^{-1}|\partial_rp_k|
 \lesssim c_k\beta(r),\qquad 0\le k<D.
\end{equation}

For $H=rp_m\bar p_np_\ell$ with $0\le m,n,\ell<D$,
we first estimate $\pi_jH$.
Since $|\xi|\ge j/4$ on $\supp\pi_j$ for $j\ge1$,
we have
\[
 \left\|\partial_\xi^b
 \left(\frac{j\pi_j(\xi)}{\ii\xi}\right)\right\|_1
 \lesssim1,\qquad 0\le b\le3.
\]
Thus the kernel of the multiplier $j\pi_j(\xi)/(\ii\xi)$
is bounded by $C\av r^{-3}$, as in the proof of
\eqref{eq:Pi-j-estimate}. Here the weight costs a factor
$\beta(y)^2/\beta(r)^2\lesssim\av{r-y}^{\frac43}$. Hence
\[
 j\beta^{-2}(r)|\pi_jH(r)|
 \lesssim\int_\R\av{r-y}^{-\frac53}
 \beta^{-2}(y)|\partial_rH(y)|\dd y.
\]
Young's inequality gives
\[
 j\|\beta^{-2}\pi_jH\|_{L^\infty_tL^2_r}
 \lesssim\|\beta^{-2}\partial_rH\|_{L^\infty_tL^2_r}.
\]
By the product rule, we have
\[
 \begin{aligned}
 \partial_rH
 ={}&(\partial_rA_m)\bar p_np_\ell
 +p_m\overline{r\partial_rp_n}p_\ell
 +p_m\bar p_n(r\partial_rp_\ell).
 \end{aligned}
\]
In each term the two undifferentiated factors supply $\beta^2$ by
\eqref{auxband}. For instance,
\[
 \|\beta^{-2}(\partial_rA_m)\bar p_np_\ell\|_{L^\infty_tL^2_r}
 \lesssim c_nc_\ell\|\partial_rA_m\|_{L^\infty_tL^2_r}
 \lesssim c_mc_nc_\ell.
\]
Estimating the other two terms in the same way, we obtain
\[
 j\|\beta^{-2}\pi_jH\|_{L^\infty_tL^2_r}
 \lesssim c_mc_nc_\ell.
\]
The Fourier transform of $p_m\bar p_np_\ell$ on $\R^3$ is supported
in the ball of radius $m+n+\ell+\frac{21}{8}$. By \eqref{rad:profile}
the same bound holds for $|\xi|$ on the support of $\wh H$ on the line.
Since the band indices are integers,
\[
 \pi_jH\ne0
 \quad\Longrightarrow\quad
 j-\tfrac34\le m+n+\ell+\tfrac{21}{8}
 \quad\Longrightarrow\quad
 j\le m+n+\ell+3.
\]
Summing over $j$, we obtain
\[
 \begin{aligned}
 \sum_{j\ge1}j2^j
 \|\beta^{-2}\pi_jH\|_{L^\infty_tL^2_r}
 \lesssim c_mc_nc_\ell
 \sum_{1\le j\le m+n+\ell+3}2^j\lesssim2^{m+n+\ell}c_mc_nc_\ell.
 \end{aligned}
\]
Since $\sum_{k=0}^{D-1}2^kc_k=\eta+\|A\|_B$ and $|\lambda|\le2$,
summing over $m,n,\ell$ gives
\begin{equation}\label{aux:source}
 \begin{aligned}
 \sum_{j\ge1}j2^j
 \|\beta^{-2}\pi_j(\lambda rF(p))\|_{L^\infty_tL^2_r}
 &\lesssim
 \sum_{m,n,\ell=0}^{D-1}
 \sum_{j\ge1}j2^j
 \|\beta^{-2}\pi_j(rp_m\bar p_np_\ell)\|
 _{L^\infty_tL^2_r}\\
 &\lesssim
 \sum_{m,n,\ell=0}^{D-1}
 2^{m+n+\ell}c_mc_nc_\ell
 =\left(\sum_{k=0}^{D-1}2^kc_k\right)^3
 =(\eta+\|A\|_B)^3.
 \end{aligned}
\end{equation}
Combining \eqref{eq:B-B} and \eqref{aux:source}, we obtain
\[
 \|\Phi(A)\|_B\le C(\eta+\|A\|_B)^3\le 8C\eta^3.
\]
For $A,\widetilde A\in B_\eta$, we write
\[
 \begin{aligned}
 F(p)-F(\widetilde p)
 =(p-\widetilde p)\bar pp+\widetilde p(\bar p-\overline{\widetilde p})p
 +\widetilde p\overline{\widetilde p}(p-\widetilde p).
 \end{aligned}
\]
Since $A_0=U_{w,0}$ is fixed, we have
$r(p-\widetilde p)=\sum_{1\le k<D}(A_k-\widetilde A_k)$.
Applying \eqref{band:inf} and the trilinear estimate in the proof
of \eqref{aux:source} to each term, we obtain
\[
 \begin{aligned}
 \|\Phi(A)-\Phi(\widetilde A)\|_B
 &\le C(\eta+\|A\|_B+\|\widetilde A\|_B)^2
 \sum_{1\le k<D}k2^k
 \|A_k-\widetilde A_k\|_{L^\infty_tL^2_r}\\
 &\le 9C\eta^2\|A-\widetilde A\|_B.
 \end{aligned}
\]
Here $C$ may be taken the same in both estimates, uniformly in
$D$ and $I$. For $9C\eta^2\le\frac12$, $\Phi$ is a contraction
of $B_\eta$ into itself. Let $A\in B_\eta$ be its fixed point.
Thus $p$ satisfies \eqref{auxeq}, and we have
\[
 \sum_{1\le j<D}j2^j
 \|T_j(\lambda rF(p))\|_{L^\infty_tL^2_r}
 =\|A\|_B\le\eta.
\]
By \eqref{auxband}, we obtain
\[
 \begin{aligned}
 |p|+|\nabla p|
 \lesssim\beta(r)\sum_{k=0}^{D-1}(1+k)c_k\le\beta(r)\sum_{k=0}^{D-1}2^kc_k
 \lesssim\eta\beta(r).
 \end{aligned}
\]
This proves \eqref{auxest}.
It remains to estimate the tail. By \eqref{band:two},
\eqref{aux:source} and $|I|^{\frac12}\le2^D$, we have
\[
 \begin{aligned}[b]
 \sum_{j\ge D}jX_j(T_j(\lambda rF(p)))
 &\lesssim |I|^{\frac12}\sum_{j\ge D}\sqrt j\,
 \|\beta^{-2}\pi_j(\lambda rF(p))\|_{L^\infty_tL^2_r}\\
 &\le\sqrt{\frac{|I|}{D}}\,2^{-D}
 \sum_{j\ge D}j2^j\|\beta^{-2}\pi_j(\lambda rF(p))\|_{L^\infty_tL^2_r}\\
 &\lesssim\eta^3\sqrt{\frac{|I|}{D}}\,2^{-D}
 \lesssim\eta^3.
 \end{aligned}
\]
This proves \eqref{auxtail}.
\end{proof}

\subsection{Estimates for the remainder}\label{sec:reduction}

Let $p$ be as in Lemma~\ref{lem:approx} and $z=w-p$. We set
\[
 Z_j=U_{w,j}-\one_{\{j<D\}}T_j(\lambda rF(p)),\quad j\ge1,\qquad
 Y=\|jX_j(Z_j)\|_{\ell_j^2}=\left(\sum_{j\ge1}j^2X_j(Z_j)^2\right)^{\frac12}.
\]
By \eqref{auxeq}, $U_z=\sum_{j\ge1}Z_j$. The bands overlap, so
$Z_j$ need not equal $\pi_jU_z$. We only use that $Z_j$ is odd and
$\supp\wh{Z_j}(t)\subset\{\xi:\big||\xi|-j\big|\le\frac78\}$.
Since $w\in C(I;\mathcal S)$ and $Z_j=U_{w,j}$ for $j\ge D$,
the sum converges in $C(I;H^1(\R))$ and $Y<\infty$.

\begin{lemma}\label{lem:bandsums}
For $z$ as above, we have
\begin{equation}\label{reduction}
 \|z\|_{L^2_rL^\infty_t}
 +\|Q(|z|+|\nabla z|)\|_{\Ltwo}\lesssim Y.
\end{equation}
For radial $G\in L^1(I;H^1(\R^3))$, we have
\begin{equation}\label{source:square}
 \big\|jX_j(T_j(rG))\big\|_{\ell_j^2}
 \lesssim\|Q^{-1}\nabla G\|_{\Ltwo}.
\end{equation}
\end{lemma}

\begin{proof}
Fix $r>0$. Since $Z_j(t,0)=0$ and the Fourier support of $Z_j(t)$ has
bounded length, the fundamental theorem of calculus and Bernstein's
inequality give
\[
 \frac{|Z_j(t,r)|}{r}
 \le\min\big\{\|\partial_r Z_j(t)\|_\infty,r^{-1}\|Z_j(t)\|_\infty\big\}
 \lesssim\min\{j,r^{-1}\}\|Z_j(t)\|_2.
\]
By the embedding $H^1(\R)\subset C_b(\R)$, the series for $U_z$
converges uniformly in $t$ and $r$. Set $K(r,j)=\min\{1,(jr)^{-1}\}$. Then
\[
\begin{aligned}
\|z(\cdot,r)\|_{L^\infty_t}\le\sum_{j\ge1}\frac{\|Z_j(\cdot,r)\|_{L^\infty_t}}{r}\lesssim\sum_{j\ge1}K(r,j)j\|Z_j\|_{L^\infty_tL^2_r}.
\end{aligned}
\]
Splitting the sum at $j=r^{-1}$, we have
\[
 \begin{aligned}
 \sum_{j\ge1}K(r,j)j^{-\frac12}
 =\sum_{1\le j\le r^{-1}}j^{-\frac12}
 +r^{-1}\sum_{j>r^{-1}}j^{-\frac32}\lesssim r^{-\frac12}.
 \end{aligned}
\]
Splitting the integral at $r=j^{-1}$ gives
\[
 \begin{aligned}
 \int_0^\infty K(r,j)r^{-\frac12}\dd r
 =\int_0^{j^{-1}}r^{-\frac12}\dd r
 +j^{-1}\int_{j^{-1}}^\infty r^{-\frac32}\dd r=4j^{-\frac12}.
 \end{aligned}
\]
Schur's test with weights $j^{-\frac12}$ and $r^{-\frac12}$ now gives
\[
 \|z\|_{L^2_rL^\infty_t}^2
 \lesssim \sum_{j\ge1}j^2\|Z_j\|_{L^\infty_tL^2_r}^2
 \le Y^2.
\]

For \eqref{source:square} and the second term in \eqref{reduction}
we use a weighted estimate for Fourier multipliers and its dual.
Let $m_j\in C^1(\R^3;\mathbb C)$ satisfy
\[
 \supp m_j\subset\{\xi:\big||\xi|-j\big|\le2\},\qquad
 |m_j|+|\nabla_\xi m_j|\lesssim j^{-\frac12}.
\]
By finite overlap, for each $\xi$ we have
\[
 \sum_{j\ge1}(|m_j|^2+|\nabla_\xi m_j|^2)
 \lesssim\sum_{\substack{j\ge1\\ ||\xi|-j|\le2}}j^{-1}
 \lesssim\av{\xi}^{-1}.
\]
By Plancherel's theorem and the product rule, we obtain
\[
 \begin{aligned}
 \sum_{j\ge1}\|m_j(-\ii\nabla)f\|_2^2
 &=\int_{\R^3}\sum_{j\ge1}|m_j(\xi)|^2
 |\wh f(\xi)|^2\dd\xi\lesssim\int_{\R^3}\av\xi^{-1}
 |\wh f(\xi)|^2\dd\xi
 =\|f\|_{H^{-\frac12}}^2,\\
 \sum_{j\ge1}\|\av x m_j(-\ii\nabla)f\|_2^2
 &=\sum_{j\ge1}\big(
 \|m_j\wh f\|_2^2+
 \|\nabla_\xi(m_j\wh f)\|_2^2\big)\lesssim\|f\|_{H^{-\frac12}}^2+\||x|f\|_2^2.
 \end{aligned}
\]
Using $\|f\|_{H^{-\frac12}}\le\|f\|_2$, we apply complex
interpolation with parameter $\frac23$ to the two weighted $L^2$
bounds for the linear operator $f\mapsto(m_j(-\ii\nabla)f)_{j\ge1}$.
We obtain
\[
 \sum_{j\ge1}\|\beta^{-1}m_j(-\ii\nabla)f\|_2^2
 \lesssim\|\av{x}^{\frac23}f\|_2^2.
\]
Near the origin we need the smaller weight $|x|^{\frac12}$.
Let $g=\one_{\{|x|\le1\}}f$. By duality and the fractional Hardy
inequality,
\[
 \|g\|_{H^{-\frac12}}
 \lesssim\||x|^{\frac12}g\|_2.
\]
Since $\beta^{-1}\le\av x$, the bound with weight $\av x$ gives
\[
 \begin{aligned}
 \sum_{j\ge1}\|\beta^{-1}m_j(-\ii\nabla)g\|_2^2
 \lesssim\|g\|_{H^{-\frac12}}^2+\||x|g\|_2^2\lesssim\||x|^{\frac12}g\|_2^2.
 \end{aligned}
\]
Applying the interpolated estimate to
$\one_{\{|x|>1\}}f$, we obtain
\begin{equation}\label{mult}
 \begin{aligned}
 \sum_{j\ge1}\|\beta^{-1}m_j(-\ii\nabla)f\|_2^2
 \lesssim\||x|^{\frac12}\one_{\{|x|\le1\}}f\|_2^2
 +\||x|^{\frac23}\one_{\{|x|>1\}}f\|_2^2=\|Q^{-1}f\|_2^2.
 \end{aligned}
\end{equation}

To prove \eqref{source:square}, we take
\[
 m_{j,k}(\xi)=-\ii\sqrt j\,\pi_j(|\xi|)
 \frac{\xi_k}{|\xi|^2},\qquad 1\le k\le3,
\]
with $m_{j,k}(0)=0$. Then we have
\[
 \sqrt j\,\pi_j(|\nabla|)G
 =\sum_{k=1}^3m_{j,k}(-\ii\nabla)\partial_{x_k}G.
\]
Since $|\xi|\ge j/4$ on the support of $\pi_j(|\xi|)$,
Lemma~\ref{propag}, \eqref{rad:profile} and \eqref{mult} give
\[
 \begin{aligned}
 \|jX_j(T_j(rG))\|_{\ell_j^2}^2
 \lesssim\sum_{j\ge1}j
 \|\beta^{-1}\pi_j(rG)\|_{L^2_{t,r}}^2\lesssim\sum_{k=1}^3\sum_{j\ge1}
 \|\beta^{-1}m_{j,k}(-\ii\nabla)\partial_{x_k}G\|_{\Ltwo}^2\lesssim\|Q^{-1}\nabla G\|_{\Ltwo}^2.
 \end{aligned}
\]
Let $f_1,\ldots,f_J\in L^2(\R^3)$ and $g\in\mathcal S(\R^3)$.
By Plancherel's theorem, Cauchy--Schwarz and \eqref{mult},
\[
 \begin{aligned}
 \left|\left(\sum_{j=1}^Jm_j(-\ii\nabla)f_j,g\right)\right|
 =\left|\sum_{j=1}^J(\beta f_j,
 \beta^{-1}\overline{m_j}(-\ii\nabla)g)\right|\lesssim\left(\sum_{j=1}^J\|\beta f_j\|_2^2\right)^{\frac12}
 \|Q^{-1}g\|_2.
 \end{aligned}
\]
By duality and integration in $t$, we obtain
\begin{equation}\label{eq:dual}
 \left\|Q\sum_{j=1}^Jm_j(-\ii\nabla)f_j\right\|_{\Ltwo}^2
 \lesssim\sum_{j=1}^J\|\beta f_j\|_{\Ltwo}^2.
\end{equation}
For the second term in \eqref{reduction}, take
\[
 m_j(\xi)=j^{-\frac32}
 \sum_{\substack{k\ge0\\|k-j|\le1}}\pi_k(|\xi|).
\]
On the Fourier support of $Z_j$, only the indices $|k-j|\le1$
can contribute to the partition of unity. Thus by \eqref{rad:profile},
\[
 z=\sum_{j\ge1}j^{\frac32}
 m_j(-\ii\nabla)(r^{-1}Z_j).
\]
Both $m_j$ and $\ii\xi_km_j$ for $1\le k\le3$ satisfy the
assumptions of \eqref{mult}. We apply \eqref{eq:dual} to these
multipliers with $f_j=j^{\frac32}r^{-1}Z_j$. Since the series for $z$
converges in $C(I;H^1(\R^3))$, we may apply Fatou's lemma along
a subsequence to obtain
\[
 \begin{aligned}[b]
 \|Q(|z|+|\nabla z|)\|_{\Ltwo}^2
 &\lesssim\|Qz\|_{\Ltwo}^2
 +\sum_{k=1}^3\|Q\partial_{x_k}z\|_{\Ltwo}^2
 \lesssim\sum_{j\ge1}j^3\|\beta r^{-1}Z_j\|_{\Ltwo}^2\\
 &\lesssim\sum_{j\ge1}j^3\|\beta Z_j\|_{L^2_{t,r}}^2
 \lesssim\sum_{j\ge1}j^2X_j(Z_j)^2=Y^2.
 \end{aligned}\qedhere
\]
\end{proof}

\subsection{Proof of Proposition~\ref{prop:high}}
\label{sec:recombine}

Set $G_*=g_1+\lambda(F(w)-F(p))$. By \eqref{band:eq} and the definition of $Z_j$, for $j\ge1$ we have
\begin{equation}\label{eq:band-difference}
 Z_j=L_j+T_j(rG_*)+T_j(rg_2)+\one_{\{j\ge D\}}T_j(\lambda rF(p)).
\end{equation}
For radial $f\in H^1(\R^3)$, Plancherel's theorem and
\eqref{rad:profile} give
\[
 \sum_{j\ge1}j^2\|\pi_j(U_f)\|_2^2=\int_{\mathbb R}
\sum_{j\ge1}j^2|\pi_j(\xi)|^2
|\wh{U_f}(\xi)|^2\dd\xi
 \lesssim  \int_{\mathbb R}|\xi|^2
|\wh{U_f}(\xi)|^2\dd\xi
 \lesssim\|\nabla f\|_2^2.
\]
Lemma~\ref{propag} and Minkowski's inequality now give
\[
 \begin{aligned}
 \big\|jX_j(L_j)\big\|_{\ell_j^2}
 &\lesssim
\left(\sum_{j\ge1}j^2
\|U_{w,j}(t_0)\|_2^2\right)^{\frac12}+
\left(\sum_{j\ge1}j^2
\|U_{w,j}(t_1)\|_2^2\right)^{\frac12}\\
&\lesssim
\|\nabla w(t_0)\|_2+\|\nabla w(t_1)\|_2\lesssim\eta,\\
 \big\|jX_j(T_j(rg_2))\big\|_{\ell_j^2}
 &\lesssim\int_I
 \left(\sum_{j\ge1}j^2\|\pi_j(rg_2(t))\|_2^2
 \right)^{\frac{1}{2}}\dd t\lesssim\|\nabla g_2\|_{L^1_tL^2_x}.
 \end{aligned}
\]
Since $p\in C(I;H^1)\cap L^\infty_{t,x}$, $G_*\in L^1(I;H^1)$.
The product estimate \eqref{eq:cubic-diff} only uses $z=w-p$ and
the bound $|w|+|p|+|\nabla p|\lesssim\eta Q$, which follows here
from \eqref{radbound} and \eqref{auxest}.
Thus by Lemma~\ref{lem:bandsums} and \eqref{eq:cubic-diff}, we obtain
\[
 \begin{aligned}
 \|jX_j(T_j(rG_*))\|_{\ell_j^2}
 &\lesssim\|Q^{-1}\nabla G_*\|_{\Ltwo}\lesssim\|Q^{-1}\nabla g_1\|_{\Ltwo}
 +\eta^2\|Q(|z|+|\nabla z|)\|_{\Ltwo}\\
 &\lesssim\|Q^{-1}\nabla g_1\|_{\Ltwo}+\eta^2Y.
 \end{aligned}
\]
Finally, by Lemma~\ref{lem:approx} and $\ell^1\subset\ell^2$,
\[
 \left(\sum_{j\ge D}j^2X_j(T_j(\lambda rF(p)))^2\right)^{\frac12}
 \le\sum_{j\ge D}jX_j(T_j(\lambda rF(p)))\lesssim\eta^3.
\]
Combining these four estimates in \eqref{eq:band-difference},
we can absorb $C\eta^2Y$ for $\eta$ sufficiently small, since
$Y<\infty$. Lemma~\ref{lem:bandsums} then gives
\[
 \begin{aligned}
 \|z\|_{L^2_rL^\infty_t}
 +\|Q(|z|+|\nabla z|)\|_{\Ltwo}
 \lesssim Y\lesssim\eta+\|Q^{-1}\nabla g_1\|_{\Ltwo}
 +\|\nabla g_2\|_{L^1_tL^2_x}.
 \end{aligned}
\]
This completes the proof of Proposition~\ref{prop:high}.\qed

\Needspace{16\baselineskip}
\section*{Statements and Declarations}

\pn{Acknowledgments}
M.~Chen was supported by the National Key R\&D Program of China
(grant~\mbox{2025YFA1018500}) and the Beijing Natural Science Foundation
(grant~1262019). J.~Shen was supported in part by the National Natural Science Foundation
of China (grant~12501617), the National Key R\&D Program of China
(grant~\mbox{2025YFA1018500}), the Fundamental Research Funds for the Central
Universities (Nankai University, grant~63261060), and the Natural
Science Foundation of Tianjin (grant~\mbox{24JCQNJC02060}). Q.~Su was supported by the State Key Laboratory of Mathematical Sciences,
Academy of Mathematics and Systems Science, Chinese Academy of Sciences,
and the National Natural Science Foundation of China
(grants 12494541 and 12421001). Y.~Wu was supported in part by the National Natural Science Foundation
of China (grant~12494544). Z.~Zhao was supported by the National Key R\&D Program of China
(grant~\mbox{2025YFA1018500}), the Beijing Natural Science Foundation
(grant~1262019), and the Beijing Institute of Technology Research Fund
Program for Young Scholars.

\pn{Data availability}
No datasets were generated or analyzed for this article.

\pn{Competing interests}
The authors declare no competing interests.

\pn{Use of AI}
The authors used ChatGPT (OpenAI) extensively to develop the proofs,
check the arguments and calculations, and draft the manuscript.
They also used it to edit the text, prepare the \LaTeX{} source,
check the references, and look for inconsistencies.
The authors critically reviewed and revised the entire manuscript
and take full responsibility for its contents.

\renewcommand{\bibliofont}{\small}

\end{document}